\documentclass[oneside, 12pt]{amsart}
\usepackage{amsmath}
\usepackage{amssymb}
\usepackage{amsbsy}
\usepackage{color}
\usepackage[usenames,dvipsnames,x11names,svgnames]{xcolor}
\usepackage[colorlinks=true,linkcolor=NavyBlue,citecolor=DarkGreen]{hyperref}
\usepackage{amsthm}
\usepackage{amscd}
\usepackage[margin=1in]{geometry}
\usepackage{mathrsfs}
\usepackage{dsfont}
\usepackage{todonotes}
\usepackage{mathtools}
\usepackage{enumitem}
\usepackage{tikz-cd}
\usepackage{cleveref}

\newtheorem{thm}{Theorem}

\newtheorem{prop}[thm]{Proposition}

\newtheorem{lem}[thm]{Lemma}

\theoremstyle{definition}

\newtheorem*{ack}{Acknowledgments}

\newcommand{\mb}{\mathbb}
\newcommand{\mc}{\mathcal}

\newcommand{\ol}{\overline}

\newcommand{\leqs}{\leqslant }
\newcommand{\geqs}{\geqslant }

\newcommand{\dd}{\mathop{}\!\mathrm{d}}
\newcommand{\dt}{\dd t}

\newcommand{\be}{\begin{equation*}}
	\newcommand{\ee}{\end{equation*} }

\newcommand{\ba}{\begin{align*}}
	\newcommand{\ea}{\end{align*}}

\newcommand{\ben}{\begin{equation}}
	\newcommand{\een}{\end{equation} }

\newcommand{\bs}{\begin{split}}
	\newcommand{\es}{\end{split}}

\newcommand{\bmu}{\begin{multline*}}
	\newcommand{\emu}{\end{multline*}}

\newcommand{\bmun}{\begin{multline}}
	\newcommand{\emun}{\end{multline}}

\let\le\leqslant
\let\leq\leqslant

\let\geq\geqslant

\author[M.~V.~Hagen]{Markus Val\aa s Hagen}
\address{Department of Mathematical Sciences, Norwegian University of Science and Technology (NTNU), 7491 Trondheim, Norway} 
\email{markus.v.hagen@ntnu.no}

\author[W.~Heap]{Winston Heap}
\email{winstonheap@gmail.com}

\thanks{Research supported in part by Grant 334466 of the Research Council of Norway.}

\begin{document}
	
	\title{Asymptotics in Selberg's Central Limit Theorem}
	\maketitle
	
	\begin{abstract}
		We show that Selberg's central limit theorem holds uniformly for $V= o(\sqrt{\log\log T})$. This settles a conjecture of Radziwi\l\l.
	\end{abstract}
	
	\section{Introduction}
	\subsection{Statement of results}
	One of the most celebrated theorems in analytic number theory is the famous central limit theorem of Selberg \cite{Selberg}. This states that $\log|\zeta(\tfrac12+it)|$ has an approximate normal distribution with mean $0$ and variance $\tfrac12\log\log T$. More precisely, it asserts that the following asymptotic holds for fixed $V\in \mathbb{R}$ and large $T$: 
	$$\frac{1}{T}\textup{meas} \bigg \{ t \in [T,2T] : \frac{\log|\zeta(\tfrac12+it)|}{\sqrt{\frac{1}{2}\log\log T}}\geq V \bigg\} \sim \int_V^\infty e^{-x^2/2} \frac{\textup{d}x}{\sqrt{2\pi}}.$$ 
	
	Since Selberg's 1946-paper, it has been a central question how far this asymptotic persists, and how the distribution then possibly changes in more extreme ranges. Selberg's methods showed that his asymptotic holds uniformly for $V\ll \sqrt{\log\log\log T}$. In 2011 this was improved to $V\ll (\log\log T)^{1/10-\varepsilon}$ by Radziwi\l\l\, \cite{Radziwill}. There, he conjectured that the asymptotic should persist up to $V=o(\sqrt{\log\log T})$. Later, Inoue \cite{Inoue} supplied a sharp upper bound improving the exponent 1/10 to 1/6. The goal of this paper is to establish the following theorem.
	
	\begin{thm}\label{mainTheorem}
		Uniformly for $V= o(\sqrt{\log\log T})$ we have 
		$$\frac{1}{T}
		\textup{meas} \bigg \{t\in [T,2T] : \frac{\log|\zeta(\tfrac12+it)|}
		{\sqrt{\frac{1}{2}\log\log T}} \geqs V \bigg\} 
		\sim 
		\int_V^\infty e^{-x^2/2} \frac{\textup{d}x}{\sqrt{2\pi}}
		$$ 
		as $T\to\infty$. 
	\end{thm} 
	
	At the level $V\sim k\sqrt{2\log\log T}$, Radziwi\l\l\ conjectured that the asymptotic should include a multiplicative correction factor $c_k$ coming from the leading asymptotic term in the random matrix theory predictions for the $2k$th moment of the Riemann zeta function -- see \cite{AABHR} for further discussion. Hence, if one believes Radziwi\l\l's conjecture, \Cref{mainTheorem} is optimal.
	
	For large $V$, although asymptotics seem currently out of reach, it is expected that the Gaussian behaviour holds up to order deep into the tails, if changing ever so slightly. For example, near the scale of the conjectured maximum of zeta, random models \cite{AHZ} predict the  corresponding probability has size roughly $e^{-V^2}$ rather than $e^{-V^2/2}$. Assuming the Riemann Hypothesis, Soundararajan was able to demonstrate Gaussian upper bounds for $V\ll \sqrt{\log\log T}\log_3T$. Unconditionally, for $V\asymp \sqrt{\log\log T}$ the sharp moment bounds of the second author, Radziwi\l\l\,\,and Soundararajan \cite{HRS, HeapSound} give near sharp bounds of the shape $\asymp e^{-(1+o(1))V^2/2}$ for $V\leqs (2\sqrt{2}-o(1))\sqrt{\log\log T}$. The $o(1)$ loss in the exponent here is essentially due to inefficiencies in applying Chernoff or Chebyshev-type inequalities. 
	
	Later, Arguin--Bailey \cite{AB} gave a more direct approach proving the sharp upper bounds $\ll V^{-1}e^{-V^2/2}$ in the same range. Subsequently, they extended their methods to lower bounds \cite{ABLower}, although for the distribution slightly off the critical line. A recent paper of Arguin--Creighton \cite{AC} resolves this issue with some new ingredients, giving the sharp lower bounds $\gg V^{-1}e^{-V^2/2}$ when $V\asymp \sqrt{\log\log T}$ for the distribution on the critical line. As we discuss shortly, we too shall work off the critical line for lower bounds and utilise new (and different) ingredients to return to the critical line, which may be of independent interest.

	\subsection{Proof ideas and motivation}
	Returning to asymptotics, let us discuss some of the proof ideas. We utilise various recent developments from the value distribution theory of the Riemann zeta function. These include the main idea from Radziwi\l\l's initial paper \cite{Radziwill}, its further developments in the moments work of Harper \cite{Harper} and Radziwi\l\l--Soundararajan \cite{RS}, and ideas from recent work of Arguin--Bourgade--Radziwi\l\l\,\cite{ABR1, ABR2} on short interval maxima and the Fyodorov--Hiary--Keating conjecture.	  
	
	The fundamental reason behind Selberg's central limit theorem is that $\log|\zeta(\tfrac12+it)|$ is well approximated in the mean by 
	\[
	\qquad\qquad\qquad\qquad
	\mc{P}(t)=\Re\sum_{p\leqs x}\frac{1}{p^{1/2+it}},
	\qquad\qquad\qquad\qquad x=T^\theta.	
	\] 
	Regarding the $p^{-it}$ as independent random variables, we would expect this sum to be normally distributed with mean zero and  variance 
	\[
	\sigma_T^2=\frac 12\sum_{p\leqs x}\frac{1}{p}\sim \frac12\log\log T.
	\]
	In \cite{Radziwill}, Radziwi\l\l\, shows that this holds true for reasonably large $x$ in a wide range of $V$: for $x=T^{1/(\log_2 T)^2}$,  
	\begin{equation}\label{rad asymp}
		\frac{1}{T}\textup{meas} \bigg \{ t \in [T,2T] : {\mc{P}(t)}\geq \sigma_T V \bigg\} \sim \Phi(V)=\int_V^\infty e^{-x^2/2} \frac{\textup{d}x}{\sqrt{2\pi}}
	\end{equation}
	uniformly in $V=o(\sqrt{\log\log T})$. The problem is then to determine how well $\log|\zeta(\tfrac12+it)|$ is approximated by $\mc{P}(t)$ in distribution. 
	
	Here, we depart from previous approaches which sought to bound large values of 
	\[
	\mc{R}(t)=\log|\zeta(\tfrac12+it)|-\mc{P}(t)
	\]
	through the explicit formula and high moments. 
	Rather than ask for a small exceptional set of large values of $|\mc{R}|$ alone,  we retain information on the large values of $\log|\zeta|$ or $\mc{P}$ in order to maintain better tail estimates. So for the upper bound, we consider the inclusion
	\begin{equation}\label{upper}
		\{\log|\zeta|>u\}\subset \{\mc{P}>u\}\cup\{\log|\zeta|>u,\mc{P}\leqs u\}
	\end{equation}
	and for the lower bound,
	\begin{equation}\label{lower}
		\{\mc{P}>u\}\subset\{\log|\zeta|>u\}\cup\{\log|\zeta|\leqs u,\mc{P}>u\}.
	\end{equation}
	It then remains to show that the rightmost sets are negligible in measure when $u=\sigma_TV$. 
	
	To understand the amount of potential overlap between $\log|\zeta|$ and $\mc{P}$ in these sets it is instructive to consider the following toy model. For the upper bound replace $\log|\zeta|$ by $\mc{P}+1$. In this idealised case, the rightmost set of \eqref{upper} is exactly the localised set
	\[
	\{u-1< \mc{P}\leqs u\}.
	\]
	Now, a short Gaussian calculation shows that 
	\[
	\textup{meas}\{\sigma_TV-1< \mc{P}\leqs \sigma_TV\}\asymp \frac{V}{\sigma_T}\Phi(V)
	\]
	and thus, for $V=o(\sqrt{\log\log T})$, this is $o(\Phi(V))$ as desired. 
	
	In general,  for Gaussian $\mc{P}$, localised sets of the form $\{u-1< \mc{P}\leqs u\}$ have measure $\ll \sigma_T^{-1}$ \emph{uniformly} in $u\in\mb{R}$. This property plays an important role in the work of Arguin--Bourgade--Radziwi\l\l\, in their resolution of the Fyodorov--Hiary--Keating conjecture \cite{ABR1, ABR2} and is essentially what allows Arguin--Bailey \cite{AB} and subsequent results \cite{ABLower, AC} to recover the prefactor $V^{-1}$ in their sharp large deviation bounds.    
	
	In our case, it allows us to overcome the aforementioned losses in Chernoff's inequality. For illustration, note that naively moving to low moments via Chernoff already gives near sharp bounds:  
	\[
	\textup{meas}\{\log|\zeta|>u,\mc{P}\leqs u\}\leqs e^{-hu}\int|\zeta|^h\ll e^{-hu}(\log T)^{h^2/4}=e^{-V^2/2}
	\]
	after setting $u=\sigma_TV$ and choosing $h=V/\sigma_T$ (optimally). Incorporating local information on $\mc{P}$ grants an additional saving of $\sigma_T$, which is sufficient for our purposes. Our upper bound proof goes roughly as follows.

	For computational purposes, we actually move to the second moment first: 
	\[
	\textup{meas}\{\log|\zeta|>u,\mc{P}\leqs u\}
	\leqs 
	e^{-2u}\int_{\{\mc{P}\leqs u\}}|\zeta|^2.
	\]
	Decomposing to local sets and applying Chernoff again, this is 
	\begin{equation}\label{model mixed moment}
		\leqs e^{-2u}\sum_{n=-\infty}^{\lceil u\rceil} e^{(2-h)n}\int_{\{n-1<\mc{P}\leqs n\}}|\zeta|^2e^{(h-2)\mc{P}}
	\end{equation}
	for any given $0<h<2$. The inner integral now resembles the $h$th moment of the zeta function as above, whilst we can expect the local condition to allow for the uniform $\sigma_T$ saving (independently of $n$). Indeed, it is known that $\mc{P}$ remains Gaussian under this alternative measure \cite{Fazz1, Fazz2}. Hence, we can expect this to be 
	\[
	\approx \frac{1}{\sigma_T}e^{-hu}(\log T)^{h^2/4}
	\]
	after summing over $n$. The same choices now lead to $\sigma_T^{-1}e^{-V^2/2}$ but since $V=o(\sigma_T)$, this is $o(\Phi(V))$ as required.  
	
	There are various technical challenges to realising the above proof. First, the length $x=T^{1/(\log_2 T)^2}$ of $\mc{P}$ in Radziwi\l\l's asymptotic \eqref{rad asymp}
	is not quite large enough and leads to double logarithmic losses in the upper bound for \eqref{model mixed moment}. The iterative arguments and good set decompositions of Harper \cite{Harper} and Radziwi\l\l--Soundararajan \cite{RS} 
	allow one to push this to $x=T^{\beta}$ with $\beta\to 0$ arbitrarily slowly, which is sufficient. These ideas are by now well explored in the literature so we shall not comment on them further here, but see e.g. \cite{Florea} for an overview. 
	
	The second difficulty is in capturing the condition $\{n-1<\mc{P}\leqs n\}$. Here, we follow the methods of Arguin--Bourgade--Radziwi\l\l\,\,\cite{ABR1} which approximate the indicator function of this set by a short Dirichlet polynomial. We elaborate further on these methods and establish the necessary tools in Section \ref{Localise sec}. 
	
	For the lower bounds we incorporate these ideas with some further ingredients. In particular, we utilise the mollification methods of Radziwi\l\l--Soundararajan in their work on the central limit theorem \cite{RS CLT}. For the mollification to be effective, one must work with the distribution shifted slightly off the critical line. To shift back to the critical line we utilise subharmonicity properties present in the average of the distribution function, an argument provided to us by AI. This is the only part of the proof which makes reference to zeros, and does so in an implicit way. 
	
	\subsection{Structure of the paper} We first detail our setup and most important tools, particularly Dirichlet polynomial approximations to $\mathds{1}_{w<\mc{P}\leqs w+1}$, in Sections \ref{prime sums sec} and \ref{Localise sec}. We then proceed to prove the asymptotic \eqref{rad asymp} in the wider range $x\leqs T^\beta$ in Section \ref{P sec}. With this in hand, we turn to our proof of Theorem \ref{mainTheorem}, beginning with the upper bound in Section \ref{upper sec} and then the lower bound in Section \ref{lower sec}.
	
	\begin{ack} We are grateful for feedback from Kristian Seip on a preliminary version of the paper. This work was initiated when the first author was visiting the second at the Max Planck Institute for Mathematics, Bonn, in July of 2025. He thanks them kindly for their hospitality. He would also like to thank the Mathematical Institute, University of Oxford, for their hospitality during his stay of May--June 2025, and Louis--Pierre Arguin and Nathan Creighton for the many enlightening discussions on the topics of this paper. 
	
	We acknowledge the use of OpenAI's ChatGPT in the development of parts of this paper. In particular, for the subharmonicity arguments of Lemmas \ref{J gauss lem} and \ref{sub h lem} which allow one to return to the critical line in the lower bound, and for the refinements to the proof of Proposition \ref{lem:upper-prime} given by the intermediary smoothing step given in Lemma \ref{smoothing lem}. AI was not used in the typesetting of this paper.

	\end{ack}

	\section{Prime sum splittings}\label{prime sums sec} 
	
	\subsection{Prime sums and truncated exponentials} A key tool used throughout this paper, based on an initial idea of Radziwi\l\l\,\,\cite{Radziwill}, allows us to write exponentials of prime Dirichlet polynomials as short sums. Our setup follows similar lines to Harper \cite{Harper}, although we do not take quite as long sums. We utilise this short section to detail this important setup. 
	
	Let 
	\[
	\beta_j=\frac{e^j}{(\log\log T)^2}
	\]
	for $j\geqs 0$. In our proofs we shall choose a final parameter $\beta$. This will satisfy
	\[
	{(\log\log T)^{-2}}<\beta=o(1)
	\]
	and let $J$ be the maximal exponent such that $\beta_{J-1}<\beta$ and set $\beta_J=\beta$. Note that $\beta$ may be less than $e\beta_{J-1}$. Also, we note the bound $J\ll \log\log\log T$.  Set 
	\[
	T_j=T^{\beta_j}
	\]
	and $T_{-1}=1$.
	For given $a>0$ consider the sums 
	\[
	Q_{j,a}(t)=\sum_{T_{j-1}<p\leqs T_j}\frac{1}{p^{1/2+a+it}},\qquad \mc{Q}_{j,a}(t)=\Re Q_{j,a}(t)
	\]
	and 
	\[
	P_{j,a}(t)=\sum_{i=0}^j Q_{i,a}(t),\qquad \mc{P}_{j,a}(t)=\Re P_{j,a}(t).
	\]
	Note that $\exp(h \mc{P}_{j,a}(t))$ serves as an approximation to $|\zeta(1/2+a+it)|^h$. In order to turn this exponential into a short Dirichlet polynomial, we work on sets where the $Q_{i,a}(t)$ are not too large and then perform a truncated Taylor expansion. 
	
	The lengths of these Taylor expansions will be dictated by the parameters
	\[
	B_0=C_0\log\log T, \qquad B_j=\beta_j^{-3/4}
	\]
	for $1\leqs j\leqs J$ and $C_0$ sufficiently large. Set
	\[
	K_j=\lceil CB_j\rceil
	\]
	with $C$ sufficiently large. Then, our so-called good sets are defined by 
	\[
	\mathscr{G}_j=\Big\{t\in[T,2T]: |Q_{i,a}(t)|\leqs B_i \,\,\,\forall\,\,\, 0\leqs i\leqs j\Big\}
	\]
	and let $\mathscr{G}=\mathscr{G}_J$. The key point is then the following. 
	
	If $|Q_{i,a}(t)|\leqs B_i$ then for any fixed $z\in\mb{C}$
	\begin{equation}\label{exp trunc}
		\bigg|\exp\big(zQ_{i,a}(t)\big)-\sum_{k\leqs K_i}\frac{z^k}{k!}Q_{i,a}(t)^k\bigg|\leqs e^{-2K_i}
	\end{equation}
	by a Taylor expansion and Stirling's formula on taking $C$ large enough in terms of $|z|$. Thus, on denoting  
	\[
	E_K(w)=\sum_{k=0}^K\frac{w^k}{k!},
	\]
	we see that 
	\begin{equation}\label{taylor}
		\exp\big(zQ_{i,a}(t)\big)=E_{K_i}(zQ_{i,a}(t))(1+O(e^{-K_i}))
	\end{equation}
	on dividing \eqref{exp trunc} through by $\exp(zQ_{i,a}(t))$ and taking $C$ large enough in terms of $|z|$ again. Note that for such $t$, the same formula holds with $Q$ replaced by its real part $\mc{Q}$.  
	
	In particular, for $t\in \mathscr{G}_j$ and fixed $z\in\mb{C}$ we have 
	\begin{equation}\label{exp P}
		\exp\big(z\mc{P}_{j,a}(t)\big)=\prod_{i=0}^jE_{K_i}(z\mc{Q}_{i,a}(t))(1+O(e^{-K_i})). 
	\end{equation}
	Given our choice of parameters, the right hand side can be seen to be  a short Dirichlet polynomial. We examine this and other properties in more detail in the following Section \ref{Localise sec}.
	Here, we note that   
	\[
	\sum_{i=0}^je^{-K_i}=o(1)
	\]
	for all $j\leqs J$ which follows from the geometric nature of the $K_i$ and the final term $K_j$ being $\gg \beta^{-3/4}\to\infty$.
	
	\subsection{Key variances and some quick properties} Before moving on, let us briefly record some important notation. For a given $a\geqs 0$, let 
	\[
	\sigma_{a,T}^2=\frac{1}{2}\sum_{p\leqs T^\beta}\frac{1}{p^{1+2a}}
	\]
	and denote $\sigma_T=\sigma_{T,0}$. The additional shift $a$ will only be used in the lower bound arguments, however we typically work generally since many of our lemmas are used in both the upper and lower bounds. 
	
	To set ideas, in the lower bound arguments we will take  
	\[
	a=\frac{1}{\beta^2\log T}.
	\] 
	Note that by the prime number theorem, with this choice we have 
	\begin{equation}\label{sigma_a}
	\sigma_{a,T}^2=\frac{1}{2}\log(1/a)+O(1)=\frac{1}{2}\log\log T+\log\beta +O(1).
	\end{equation}
	In particular, for $V=o(\sqrt{\log\log T})$, which shall be assumed throughout, we have $V=o(\sigma_{T,a})$, or rather, $\sigma_{T,a}^{-1}=o(V^{-1})$ as shall occur in applications. Finally, on occasion we shall have use for the notation
	\[
	\sigma_{a,T,j}^2=\frac{1}{2}\sum_{p\leqs T_j}\frac{1}{p^{1+2a}}
	\]
	so that $\sigma_{a,T}=\sigma_{a,T,J}$.
	
	\section{Dirichlet polynomial approximations to indicator functions}\label{Localise sec}
	
	\subsection{Upper bounds for indicator functions} Throughout our proofs we require upper bounds for integrals of the form 
	\[
	\int_{t\in\mathscr{G}_j: \,\,\mc{P}_{j,a}(t)>u}f(t) \dt,
	\]
	or with $\mc{P}_{j,a}(t)<u$, where $f$ is some positive function e.g.\,\,appearing as $|\zeta|^2$ or the square modulus of some Dirichlet polynomial. As outlined in the introduction, we can decompose this as a sum of local integrals and then apply Chernoff's inequality in one way or another to arrive at the integral 
	\[
	\int_{t\in\mathscr{G}_j:\,\, w<\mc{P}_{j,a}(t)\leqs w+1}e^{h\mc{P}_{j,a}(t)}f(t) \dt
	\]
	with $h,w\in \mb{R}$. Our goal is then to bound the integral independently of $w$ whilst acquiring a saving of $\sigma_T$ from the localisation. 
	
	To compute such integrals, we approximate the indicator function $\mathds{1}_{w< \mc{P}\leqs w+1}$ by a Dirichlet polynomial via Fourier inversion and then the Taylor expansion of $e^{i\mc{P}_a(t)x}$ given in the previous section. As usual, it is preferable to smooth things beforehand since $\widehat{\mathds{1}_{[0,1]}}$ is a sinc function i.e.\,has undesirable properties such as weak decay. Our treatment of this process roughly follows Arguin--Bourgade--Radziwi\l\l\,\cite{ABR1} -- see Section 7 there.
	
	Throughout we use the Fourier convention 
	\[
	\widehat{F}(x)=\int_\mb{R}F(y)e^{-i xy}\dd y.
	\]
	Let $F_\Omega$ be a nonnegative Schwartz function such that $\mathrm{Supp}\,\widehat{F_\Omega}\subseteq [-\Omega,\Omega]$ with $\Omega>0$, and
	\[
	\int_\mb{R}F_\Omega(x)\dd x=1.
	\] 
	For a given $R>0$, consider the convolution
	\begin{equation}\label{G}
		G(y):=\int_{-R}^{R+1}F_\Omega(y-x)\dd x. 
	\end{equation}
	This function will provide our upper bound for $\mathds{1}_{0<y\leqs 1}$. Note that since $G$ is a convolution and $\mathrm{Supp}\,\,\widehat{F_\Omega}\subseteq [-\Omega,\Omega]$, we also have $\mathrm{Supp}\,\,\widehat{G}\subseteq [-\Omega,\Omega]$. Also, $\|\widehat{G}\|_1<\infty$ since $|\widehat{F}|\leqs 1$. 
	Although not absolutely necessary, it will considerably simplify later 
	calculations if we take
	\[
	\Omega\leqs 1/3,
	\]
	which we henceforth assume. We then have the following.

	\begin{lem}\label{DP approx lem} For fixed $h\in\mb{R}$ define 
		\[
		D_{h,i}(\tau, t)=E_{K_i}\bigg(\Big(\frac{h}{2}+i\tau\Big)\mc{Q}_{i,a}(t)\bigg)
		\]
		and set 
		\begin{equation}\label{A}
			A_{h,w,j}(t)={ \frac{1}{2\pi}}\int_\mb{R}\widehat{G}(\tau)e^{- i w \tau}\prod_{i=0}^j D_{h,i}(\tau, t) \dd \tau.
		\end{equation}
		Then for $t\in\mathscr{G}_j$, 
		\[
		e^{h\mc{P}_{j,a}(t)}\mathds{1}_{w< \mc{P}_{j,a}(t)\leqs w+1} \leqs 4 |A_{h,w,j}(t)|^2
		\]
		uniformly in $w\in\mb{R}$. 
	\end{lem}	
	\begin{proof}
		First, note that from the properties of $F_\Omega$, we have $0\leqs G(y)\leqs 1$ always. Choose $R$ sufficiently large such that 
		\[
		\int_{-R}^R F_\Omega(x)\dd x \geqs 3/4.
		\]
		Then for $0\leqs y\leqs 1$  
		\[
		G(y)\geqs 3/4
		\]
		since the change of variables $y-x\mapsto x$ in $G$ leaves an integral over a region containing $[-R,R]$. Hence, 
		\[
		\mathds{1}_{0< y\leqs 1}\leqs \tfrac43 G(y)=\tfrac43\cdot \tfrac{1}{2\pi}\int_{\mb{R}}\widehat{G}(\tau)e^{ i \tau y}\dd \tau
		\]
		and it essentially remains for us to replace $y$ by $\mc{P}_{j,a}(t)-w$, multiply by $e^{h\mc{P}_{j,a}(t)/2}$, and  approximate the exponentials by $E_K$. 
		
		Now, on $\mathscr{G}_j$ we have $|Q_{i,a}(t)|\leqs B_i$ for all $i\leqs j$ and so inverting \eqref{exp P} gives 
		\begin{equation}\label{Dhj}
			\prod_{i=0}^j D_{h,i}(\tau, t)=e^{(h/2+ i\tau)\mc{P}_{j,a}(t)}\prod_{i=0}^j(1+O(e^{-K_i})).
		\end{equation}
		Note that $\tau$ is fixed since $\widehat{G}$ has compact support. Hence, 
		\[
		A_{h,w,j}(t)=\frac{1}{2\pi}e^{\tfrac{h}{2}\mc{P}_{j,a}(t)}\int_\mb{R}\widehat{G}(\tau)e^{i \tau(\mc{P}_{j,a}(t)-w)}\prod_{i=0}^j(1+O(e^{-K_i}))\dd\tau.
		\]
		Writing 
		\begin{equation}\label{eta}
			\eta_T=\sum_{i=0}^je^{-K_i}=o(1)
		\end{equation}
		we find that  
		\begin{equation}\label{AhwtoG}
			A_{h,w,j}(t)=e^{\tfrac{h}{2}\mc{P}_{j,a}(t)}(G(\mc{P}_{j,a}(t)-w)+O(\eta_T\|\widehat G\|_1))
		\end{equation}
		uniformly in $w$ for $t\in\mathscr{G}_j$. 
		
		Then, since $G(\mathcal{P}_{j,a}(t)-w)\geqs 3/4$ if $w<\mathcal{P}_{j,a}(t)\leqs w+1$, the term in parentheses above is at least $1/2$ for sufficiently large $T$ since $\|\widehat{G}\|_1$ is independent of $T$. Hence, for such $t$ we have 
		\[
		|A_{h,w,j}(t)|\geqs \frac{1}{2} e^{h\mc{P}_{j,a}(t)/2}
		\]
		and the result follows.
	\end{proof}
	
	\subsection{Properties of the Dirichlet polynomial} We take this opportunity to record some important properties of the double Dirichlet polynomial occurring in $|A|^2$. Expanding, we have   
	\begin{equation}\label{AhwSquaredDefinition}
		|A_{h,w,j}(t)|^2={ \frac{1}{(2\pi)^2}}\int_{\mb{R}^2}\widehat{G}(\tau_1)\overline{\widehat{G}(\tau_2)}e^{- i w (\tau_1-\tau_2)}D_{\tau_1,\tau_2,h,j}(t) \dd \tau_1 \dd \tau_2
	\end{equation}
	where
	\[
	D_{\tau_1,\tau_2,h,j}(t)=\prod_{i=0}^j D_{h,i}(\tau_1, t)\ol{D_{h,i}(\tau_2, t)}.
	\]
	Write 
	\[
	\alpha_1=\frac{h}{2}+i\tau_1,\qquad \alpha_2=\frac{h}{2}-i\tau_2.
	\]
	Then from the definition in terms of $E_{K_i}$, the local factor at $i$ satisfies 
	\[
	D_{h,i}(\tau_1, t)\ol{D_{h,i}(\tau_2, t)}
	=
	\sum_{k\leqs 2K_i}\bigg(\sum_{\substack{k_1+k_2=k\\k_1,k_2\leqs K_i}}\frac{\alpha_1^{k_1}\alpha_2^{k_2}}{k_1!k_2!}\bigg)\mc{Q}_{i,a}(t)^k.
	\]
	By the multinomial theorem,  
	\[
	\mc{Q}_{i,a}(t)^k=\frac{k!}{2^k}\sum_{\substack{p|m,n\implies T_{i-1}<p\leqs T_i\\\Omega(m)+\Omega(n)=k}}\frac{g(m)g(n)}{(mn)^{1/2+a}}(m/n)^{-it}
	\]
	where $g$ is the multiplicative function satisfying $g(p^r)=1/r!$. Hence, 
	\begin{equation}\label{local factor}
		D_{h,i}(\tau_1, t)\ol{D_{h,i}(\tau_2, t)}
		=
		\sum_{\substack{p|m,n\implies T_{i-1}<p\leqs T_i\\\Omega(m)+\Omega(n)\leqs 2K_i}}\frac{g(m)g(n)\gamma_{K_i,\Omega(m)+\Omega(n)}(\alpha_1,\alpha_2)}{(mn)^{1/2+a}}(m/n)^{-it}
	\end{equation}
	where
	\[
	\gamma_{K,k}(\alpha_1,\alpha_2)=2^{-k}\sum_{\substack{k_1+k_2=k\\k_1,k_2\leqs K}}
	\binom{k}{k_1}\alpha_1^{k_1}\alpha_2^{k_2}.
	\]
	Note that $\gamma_{K,0}(\alpha_1,\alpha_2)=1$, $\gamma_{K,k}(
	\alpha_1,\alpha_2)=2^{-k}(\alpha_1+\alpha_2)^k$ for $0\leqs k\leqs K$ and $\gamma_{K,k}(
	\alpha_1,\alpha_2)=0$ if $k>2K$.

	Forming the product, we arrive at a formula for $D$ which will be used throughout the paper:  
	\begin{equation}\label{D form}
		D_{\tau_1,\tau_2,h,j}(t)=\sum_{m,n\geqs 1}\frac{a_{\tau_1,\tau_2,h,j}(m,n)}{(mn)^{1/2+a}}(m/n)^{-it}.
	\end{equation}
	where
	\begin{equation}\label{a explicit formula for any m n}
		a_{\tau_1,\tau_2,h,j}(m,n)
		=
		g(m)g(n)\prod_{i=0}^j\gamma_{K_i,\Omega(m_i)+\Omega(n_i)}(\alpha_1,\alpha_2)
	\end{equation}
	and $m_i,n_i$ denote the parts of $m,n$ supported on primes from $(T_{i-1},T_i]
	$. 
	
	Note that each local factor \eqref{local factor} is a (double) Dirichlet polynomial of length at most $T_i^{2K_i}=T^{2\beta_iK_i}\ll T^{2C\beta_i^{1/4}}$. Hence the exponent in the length of $D_{\tau_1,\tau_2,h,j}(t)$ is 
	\[
	\ll \sum_{i=0}^j \beta_i^{1/4}\ll \beta^{1/4}=o(1)
	\]
	for all $j\leqs J$ by the geometric nature of the $\beta_i$. 
	
	Regarding the coefficients, for primes $p\in (T_{i-1},T_i]$ with $i\leqs j$, we have 
	\begin{equation}\label{a on pp}
		a_{\tau_1,\tau_2,h,j}(p^r,p^s)=\frac{(h+i(\tau_1-\tau_2))^{r+s}}{2^{r+s}r!s!}
	\end{equation}
	for $r+s\leqs K_i$ and, specifically,
	\[
	a_{\tau_1,\tau_2,h,j}(p,p)=\frac14(h+i(\tau_1-\tau_2))^{2}.
	\]
	In general, trivially bounding and removing the conditions $k_1,k_2\leqs K$ in $\gamma_{K,k}$, we have the crude bound
	\begin{equation}\label{crude}
		|a_{\tau_1,\tau_2,h,j}(m,n)|\leqs g(m)g(n)\Big(\frac{|\alpha_1|+|\alpha_2|}{2}\Big)^{\Omega(m)+\Omega(n)}
	\end{equation}
	which will be used throughout, possibly without further reference. 
	Note that by multiplicativity, this implies the divisor bound $a_{\tau_1,\tau_2,h,j}(m,n)\ll m^\epsilon n^\epsilon$ for bounded $h,\tau_1,\tau_2$ since $c^r/r!\leqs e^c$ and $\omega(n)\ll \log n/\log\log n$.

	Finally, we note that on occasion it will be useful to view $A_{h,w,j}(t)$ directly as a double Dirichlet polynomial, by interchanging the integral and finite sum in its definition. That is, we may write $A_{h,w,j}(t)=\sum_{m,n}a'(m,n)(mn)^{-1/2-a}(m/n)^{-it}$ for some complex coefficients $a'(m,n)$. Note that this is a short Dirichlet polynomial supported on primes $p\leqs T_j$.
	

	\subsection{A fundamental lemma}	With these properties in hand, we prove the following fundamental estimate which, along with its proof techniques, will be used throughout.

	
	\begin{lem}\label{local lem}
		Uniformly for $h$ in a fixed bounded interval and $w\in\mb{R}$, 
		\[
		\frac{1}{T}\int_{t\in \mathscr{G}:\, w<\mc{P}_{j,a}(t)\leqs w+1}e^{h\mc{P}_{j,a}(t)}\dt\ll 
		\frac{e^{h^2\sigma_{a,T,j}^2/2}}{\sigma_{a,T,j}}.
		\]
	\end{lem}
	\begin{proof}
		We drop the subscripts $j$ for simplicity. By Lemma \ref{DP approx lem} we have 
		\begin{align*}
			\frac{1}{T}\int_{t\in \mathscr{G}:\, w<\mc{P}_{a}(t)\leqs w+1}e^{h\mc{P}_{a}(t)}\dt
			\ll &
			\,\frac{1}{T}\int_T^{2T}|A_{h,w}(t)|^2 \dt
			\\
			= &
			{ \frac{1}{(2\pi)^2}}\int_{\mb{R}^2}\widehat{G}(\tau_1)\overline{\widehat{G}(\tau_2)}e^{- i w (\tau_1-\tau_2)}\frac{1}{T}\int_T^{2T}D_{\tau_1,\tau_2,h}(t)\dt \dd \tau_1 \dd \tau_2.
		\end{align*}
		By \eqref{D form}, the fact that $D$ is a short Dirichlet polynomial, and the divisor bound for its coefficients, orthogonality gives 
		\[
		\frac{1}{T}\int_T^{2T}D_{\tau_1,\tau_2,h}(t)\dt
		=
		\sum_{n\geqs 1}\frac{a_{\tau_1,\tau_2,h}(n,n)}{n^{1+2a}}
		+O(T^{-1+\epsilon}).
		\]
		The error term here contributes $O(T^{-1+\epsilon})$ since $\widehat{G}$ is bounded and of compact support. 
		
		Factorising, the main term satisfies 
		\[
		\sum_{n\geqs 1}\frac{a_{\tau_1,\tau_2,h}(n,n)}{n^{1+2a}}
		=
		\prod_{i=0}^j \sum_{n_i}\frac{g(n_i)^2\gamma_{K_i,2\Omega(n_i)}(\alpha_1,\alpha_2)}{n_i^{1+2a}}.
		\]
		We now remove the restrictions on the number of prime factors in each local factor.
		Note that without the condition $k_1,k_2\leqs K$ in the $\gamma_{K,k}$ sum, it is simply given by $2^{-k}(\alpha_1+\alpha_2)^k$. Thus, by Rankin's trick in the form $\mathds{1}_{k_1\,\, \mathrm{or}\,\, k_2>K_i}\leqs e^{k_1+k_2-K_i}$, trivially bounding the error gives the local factor at $i$ as
		\begin{equation}\label{main vs error}
			\sum_{n_i}\frac{g(n_i)^2((\alpha_1+\alpha_2)/2)^{2\Omega(n_i)}}{n_i^{1+2a}}
			-
			O\bigg(e^{-K_i}\sum_{n_i}\frac{g(n_i)^2(e/2)^{2\Omega(n_i)}(|\alpha_1|+|\alpha_2|)^{2\Omega(n_i)}}{n_i^{1+2a}}
			\bigg).
		\end{equation}
		Expressing these sums as Euler products over $p\in(T_{i-1},T_i]$, the ratio of the error term to the main term is, for some constant $C_{\alpha_1,\alpha_2}$, 
		\[
		\ll e^{-K_i}\exp\Big(C_{\alpha_1,\alpha_2}\sum_{T_{i-1}<p\leqs T_i}\frac{1}{p}\Big)\ll e^{-K_i/2}
		\]
		since $|\alpha_j|$ are bounded and the logarithmic prime sum is bounded for $i> 0$ whilst at $i=0$ it is $\ll \log\log T\leqs \varepsilon K_0$ on taking the constant $C$ in the definition of $K_i$ large enough. 
		
		Hence, 
		\begin{align*}
			\sum_n\frac{a_{\tau_1,\tau_2,h}(n,n)}{n^{1+2a}}
			= &
			\prod_{i=0}^j (1+O(e^{-K_i/2}))\sum_{n_i}
			\frac{g(n_i)^2((\alpha_1+\alpha_2)/2)^{2\Omega(n_i)}}
			{n_i^{1+2a}}
			\\
			= &(1+o(1))\prod_{p\leqs T_j}\sum_{m\geqs 
			0}\frac{(h+i(\tau_1-\tau_2))^{2m}}{2^{2m}m!^2p^{m(1+2a)}}
		\end{align*}
		since $\sum_{i=0}^j e^{-K_i/2}=o(1)$. Thus, we arrive at 
		\begin{equation}\label{diag a sum}
			\sum_n\frac{a_{\tau_1,\tau_2,h}(n,n)}{n^{1+2a}}
			=
			(1+o(1))\prod_{p\leqs T_j}I_0\bigg(\frac{h+i(\tau_1-\tau_2)}
			{p^{1/2+a}}
			\bigg)
		\end{equation}
		where $I_0$ is the standard first modified Bessel function, $I_0(z)=\sum_{m\geqs 0}(z/2)^{2m}/m!^2$.

		From the well known formula $I_0(z)=\int_0^{2\pi}e^{z\cos\theta}\dd\theta/2\pi$ we see that $|I_0(x+iy)|\leqs I_0(x)$. Thus, the product over small primes $p<A$, say, gives $\ll 1$ uniformly in $\tau_j$. On larger primes we take $A$ sufficiently large in terms of $h,\tau_j$ and proceed from the Taylor series for $I_0$ to give something 
		\[
		\ll
		 \prod_{A<p\leqs T_j}\bigg(1+\frac{h^2-(\tau_1-
		\tau_2)^2+2ih(\tau_1-\tau_2)}{4p^{1+2a}}+O(p^{-4/3})\bigg)
		\ll 
		e^{{h^2\sigma_{a,T,j}^2}/2} \cdot e^{-(\tau_1-
		\tau_2)^2\sigma_{a,T,j}^2/2}
		\] 
		uniformly in the $\tau_j$.
		
		Performing the outer integration with respect to $\tau_1,\tau_2$, a change of variables and the $L^1$ boundedness of $\widehat{G}$ gives 
		\[
		\int_{\mb{R}^2}|\widehat{G}(\tau_1)||\widehat{G}(\tau_2)|e^{-(\tau_1-\tau_2)^2\sigma_{a,T,j}^2/2} \dd \tau_1 \dd \tau_2
		\ll \frac{1}{\sigma_{a,T,j}},
		\]
		as desired.
	\end{proof}
	
	With our notation and these basic results in hand, we can move on to the proof proper. 
	
	\section{Asymptotics for the distribution of $\mc{P}_{J,a}(t)$}\label{P sec}
	
	In this section we refine the tools developed in the previous section to prove the following fundamental asymptotic result. 
	
	\begin{prop}
		\label{lem:upper-prime}
		Let 
		$0\leqs a\leqs 1/\beta^2\log T$.
		Then uniformly for $1\leq V=o(\sqrt{\log\log T})$ we have
		$$
		\frac1T\operatorname{meas}
		\{t\in\mathscr G:\mathcal P_{J,a}(t)>V\sigma_{a,T}\}
		=(1+o(1))\Phi(V).
		$$
	\end{prop}

	As usual, we proceed via the moment generating/characteristic function. Our argument is analogous to the following familiar strategy, with some refinements. Applying Perron's formula and switching integral and expectation the left hand side is
	\[
	\frac{1}{2\pi i }\int_{h-i\infty}^{h+i\infty} e^{-V\sigma_{a,T} s} \mathbb{E}[e^{s\mc{P}_{J,a}(t)}]\frac{\dd s}{s}
	\] 
	where $h>0$ can be chosen. Since $\mc{P}$ is approximately Gaussian, the inner expectation of the characteristic function is roughly $\exp(\sigma_{a,T}^2s^2/2)$. The integrand then contains a saddle point at $s=h=V/\sigma_{a,T}$, and thus upon localising around this point the result follows by standard asymptotic methods. 
	  
	For consistency, we shall work with Fourier, rather than Mellin, transforms. Then in analogy with the above argument, our starting point is  to choose the ``line of integration".    
	For this, we proceed via the following exact form of Chernoff's inequality: 
	\begin{equation}\label{fancyConvoTekkersEqualityStart}
		\frac{1}{T}\textup{meas}\{t \in \mathscr{G} : \mc{P}_{J,a}(t)> u\} 
		=
		h\int_u^\infty e^{-hv} \left(\frac{1}{T}\int_{\mathscr{G}}
		e^{h\mathcal{P}_{J,a}(t)}\mathds{1}_{u<\mathcal{P}_{J,a}(t)\leq 
		v} \dt 
		\right)\textup{d}v, 
	\end{equation}
	valid for any $h>0$, which follows on interchanging the order of integration. To set ideas, we note that we will choose 
	\[
	h=V/\sigma_{a,T}
	\] 
	and apply our results with $u=V\sigma_{a,T}$. We also note that with these choices, a short calculation will show that any additive error of size $O(e^{h^2\sigma_{a,T}^2/2}/\sigma_{a,T})$ for the inner integral will result, after integrating with respect to $v$, in a tolerable error $O(e^{-V^2/2}/\sigma_{a,T})=o(\Phi(V))$ since $V=o(\sigma_{a,T})$.
		
	Now, as before, we would like to smooth the above indicator function so that we have compact support on the Fourier side. It turns out that we can directly replace the indicator function with a smoothed version with tolerable additive losses, rather than carry out any pre-smoothing steps or work with uniform limits of smooth approximations. Indeed, for $K$ of mass one and sufficient decay, $K*\mathds{1}_{(u,v]}$ acts as a good approximation to $\mathds{1}_{(u,v]}$ on  $(u,v]$, and only differs outside of this on an essentially bounded interval. But on bounded intervals we have Lemma \ref{local lem} which gives the tolerable error $O(e^{h^2\sigma_{a,T}^2/2}/\sigma_{a,T})$. This is the content of the following lemma.

	
	\begin{lem}\label{smoothing lem}
		Let $K:\mb{R}\to\mb{R}$ be a positive function satisfying $\int_\mb{R}
		K(x)dx=1$ and $\int_\mb{R}|x|K(x) \dd x <\infty$. Then
		\[
		\frac{1}{T}\int_{\mathscr{G}}
		e^{h\mathcal{P}_{J,a}(t)}\mathds{1}_{u<\mathcal{P}_{J,a}(t)\leq v} \dt
		=
		\frac{1}{T}\int_{\mathscr{G}}
		e^{h\mathcal{P}_{J,a}(t)}(K*\mathds{1}_{(u,v]})(\mathcal{P}_{J,a}(t)) \dt
		+
		O\bigg(\frac{e^{h^2\sigma_{a,T}^2/2}}{\sigma_{a,T}}\bigg).
		\]
	\end{lem} 
	
	\begin{proof}
		Consider the difference
		$
		\mathds{1}_{(u,v]}(\mc{P})-(K*\mathds{1}_{(u,v]})(\mc{P}).
		$
		On applying $1=\int_\mb{R}K(x)\dd x$ and unfolding the convolution we have that 
		\[
		\left|\int_\mb{R}K(x)\big(\mathds{1}_{u<\mc{P}\leqs v}-\mathds{1}_{u+x<\mc{P}
			\leqs v+x}\big)\dd x \right|
		\leqs 
		\int_\mb{R}K(x)\big(\mathds{1}_{u-|x|<\mc{P}\leqs u+|x|}+\mathds{1}_{v-|x|
			<\mc{P}
			\leqs v+|x|}\big)\dd x.
		\] 
		Integrating against $e^{h\mathcal{P}_{J,a}(t)}$ over $t\in\mathscr{G}$ and interchanging orders of integration, Lemma \ref{local lem} gives 
		\[
		\frac{1}{T}\int_{t\in \mathscr{G}:\, u-|x|<\mc{P}_{J,a}(t)\leqs u+|x|}e^{h\mc{P}_{J,a}(t)}\dt
		\ll 
		(1+|x|)\frac{e^{h^2\sigma_{a,T}^2/2}}{\sigma_{a,T}}
		\]
		after partitioning into unit intervals. Integrating against $K$ and applying the assumption $\int_\mb{R}|x|K(x)\dd x<\infty$, the result follows.
	\end{proof}
	
	Given the above observation regarding the error, it suffices to consider the integral  
	\begin{equation}\label{smooth unfold}
		\frac{1}{T}\int_{\mathscr{G}}
		e^{h\mathcal{P}_{J,a}(t)}(K*\mathds{1}_{(u,v]})(\mathcal{P}_{J,a}(t)) \dt
		=
		\int_{u}^v \frac{1}{T}\int_{\mathscr{G}_J} e^{h\mathcal{P}_{J,a}(t)} K(\mathcal{P}_{J,a}(t)-w) \dt \textup{d}w.
	\end{equation}
	We choose 
	\[
	K(x)=\frac{G(x)^2}{\|G^2\|_1}
	\]
	with $G$ from the previous section, as given by \eqref{G}. This satisfies the conditions of the lemma since, clearly, $\int K=1$ and a short calculation starting with $G(x)^2\leqs G(x)$, unfolding the convolution, applying the triangle inequality and then $\int |x| F(x)\dd x <\infty$, which follows from $F$ being Schwartz, shows that $\int |x| K(x)\dd x <\infty$.  
	
	For the integrand on the right of \eqref{smooth unfold}, we give an asymptotic version of Lemma \ref{DP approx lem}.
	
	\begin{lem}\label{sharper lem}Let $A_{h,w,J}(t)$ be given by \eqref{A}. Then for $t\in 
		\mathscr{G}$ we have 
		\begin{equation}\label{sharperAhwtoG}
			e^{h\mathcal{P}_{J,a}(t)}K(\mathcal{P}_{J,a}(t)-w)=\frac{|A_{h,w;J}(t)|^2}{\|
				G^2\|_1}+o\left(\frac{e^{h\mathcal{P}_{J,a}(t)}}{1+(\mathcal{P}_{J,a}
				(t)-w)^2}\right)
		\end{equation}
	\end{lem}
	\begin{proof}
		Writing $z_j=(h/2+i\tau)\mc{Q}_{j,a}(t)$, we have from the definition 
		\[
		e^{z_j}=D_{h,j}(\tau,t)+\sum_{k=K_j+1}^\infty \frac{z_j^k}{k!}
		\] 
		so that on multiplying we get 
		\[
		\prod_{j=0}^J D_{h,j}(\tau,t)=e^{\sum_{j=0}^J z_j}(1+r_t(\tau)),
		\]
		where 
		\[
		r_t(\tau)=\prod_{j=0}^J\bigg(1-e^{-z_j}\sum_{k=K_j+1}^{\infty}\frac{z_j^k}{k!}
		\bigg)-1.
		\] 
		The estimate in \eqref{Dhj} is that $r_t(\tau)\ll \eta_T=o(1)$; we first aim to give a bound with additional uniformity in $\tau$ using the compact support of $\widehat{G}$.
		
		For $t\in \mathscr{G}$, we have on the circle $|w|\leq \Omega+1$ that $|(h/2+iw)\mc{Q}_{j,a}(t)|\leq (\Omega+1+|h|/2)B_j$, so uniformly for $|\tau-w|\leq \Omega/2$, we have $$r_{t}(\tau)\ll \eta_T$$ on taking $C$ in $K_j=\lceil CB_j\rceil$ sufficiently large in terms of $h$ and $\Omega$.  
		Since $r_t(\tau)$ is analytic, Cauchy's integral formula immediately gives that also $r_{t}'(\tau)\ll \eta_T$ and $r_{t}''(\tau)\ll \eta_T$ from this uniformity. This in turn gives, by twice integrating by parts, the bound 
		$$\int_{\mathbb{R}} \widehat{G}(\tau)r_t(\tau)e^{i\tau x} \, \textup{d}\tau 
		\ll_G \frac{\eta_T}{1+|x|^2}$$ for any $x$. Then by Fourier inversion 
		\begin{align*} 
			e^{h\mc{P}_{J,a}(t)} K(\mathcal{P}_{J,a}(t)-w) &= \frac{e^{h\mc{P}_{J,a}(t)}}
			{\|G^2\|_1}|G(\mc{P}_{J,a}(t)-w)|^2 \\ 
			&= \frac{e^{h\mc{P}_{J,a}(t)}}{\|G^2\|_1} \left|\frac{1}{2\pi} 
			\int_{\mathbb{R}} \widehat{G}(\tau)e^{i\tau(\mc{P}_{J,a}(t)-w)}\, 
			\textup{d}\tau \right|^2 \\ 
			&= \frac{1}{\|G^2\|_1} \left|\frac{1}{2\pi} \int_{\mathbb{R}} 
			\widehat{G}(\tau)e^{-i\tau w} \biggl(\prod_{j=0}^J D_{h,j}(\tau,t)-
			r_t(\tau)e^{(h/2+i\tau)\mc{P}_{J,a}(t)}\biggr) \, \textup{d}\tau \right|
			^2 \\
			&= \frac{1}{\|G^2\|_1} \left|A_{h,w;J}(t)+ O\left(\frac{\eta_Te^{h/
					2\mc{P}_{J,a}(t)}}{1+|\mc{P}_{J,a}(t)-w|^2}\right)\right|^2 \\
			&= \frac{1}{\|G^2\|_1} \left(|A_{h,w;J}(t)|^2+ 
			O\left(\frac{\eta_Te^{h\mc{P}_{J,a}(t)}}{1+|\mc{P}_{J,a}(t)-w|
				^2}\right)\right), 
		\end{align*}
		where we used compact support of the Fourier transform, and the fact 
		that $|A_{h,w;J}(t)|\ll e^{h/2\mc{P}_{J,a}(t)}$. This completes the proof.
	\end{proof}
	
	We combine our results so far in the following.

	\begin{lem}\label{radziwillTransitionez}
		Let $u=V\sigma_{a,T}$, $h=V/\sigma_{a,T}$ and $V=o(\sqrt{\log\log 
			T})$. 
		Then for 
		\[
		0\leqs a\leqs \frac{1}{\beta^2\log T}
		\]
		we 
		have 
		\[
		\frac{1}{T}\textup{meas}\{t \in \mathscr{G} : \mc{P}_{J,a}(t)>u\}
		=
		\frac{1}{T\|G^2\|_1}\int_u^\infty e^{-hw}\int_{\mathscr G}|A_{h,w;J}
		(t)|^2\,\textup{d}t\,\textup{d}w + o(\Phi(V)).
		\]
	\end{lem}

	\begin{proof}
		Combining \eqref{fancyConvoTekkersEqualityStart} and Lemma \ref{smoothing lem} we have 
		\[
		\frac{1}{T}\textup{meas}\{t \in \mathscr{G}_J : \mc{P}_{J,a}(t)>u\} 
		=
		h\int_u^\infty e^{-hv}\int_{u}^v \frac{1}{T}\int_{\mathscr{G}_J} 
		e^{h\mathcal{P}_{J,a}(t)} K(\mathcal{P}_{J,a}(t)-w) \dt \textup{d}
		w\textup{d}v
		+o(\Phi(V))
		\]
		since after integrating with respect to $v$, the error term from Lemma \ref{smoothing lem} becomes
		\[
		\frac{e^{-hu}e^{h^2\sigma_{a,T}^2/2}}{\sigma_{a,T}}
		=
		\frac{e^{-V^2/2}}{\sigma_{a,T}}
		=
		o(\Phi(V))
		\]
		since $V=o(\sigma_{a,T})$.
		
		Applying Lemma \ref{sharper lem}, the main term contribution is 
		\[
		h\int_u^\infty e^{-hv}\int_{u}^v \frac{1}{T}\int_{\mathscr{G}} 
		\frac{|A_{h,w;J}(t)|^2}{\|G^2\|_1} \dt \textup{d}
		w\textup{d}v
		=
		\frac{1}{T\|G^2\|_1}\int_u^\infty e^{-hw}\int_{\mathscr{G}}|A_{h,w;J}
		(t)|^2\,\textup{d}t\,\textup{d}w,
		\]
		as desired, after swapping orders of integration. 
		
		The error term is little `oh' of
		\[
		h\int_u^\infty e^{-hv}\int_u^v\frac{1}{T}\int_{\mathscr{G}} 
		\frac{e^{h\mathcal{P}_{J,a}(t)}}{1+(\mathcal{P}_{J,a}(t)-w)^2}\,
		\textup{d}t\textup{d}w\textup{d}v.
		\]
		Partitioning into unit intervals, the inner integral is 
		\begin{align*}
			\frac1T\int_{\mathscr G}\frac{e^{h\mathcal P_{J,a}(t)}}{1+
				(\mathcal P_{J,a}(t)-w)^2}\,\mathrm dt
			&\ll\sum_{n\in\mathbb Z}\frac{1}{1+n^2}\cdot
			\frac1T\int_{\mathscr G : w+n<\mc{P}_{J,a}(t)\leqs w+n+1}
			{e^{h\mathcal P_{J,a}(t)}}\,\mathrm dt\\
			&\ll \frac{e^{h^2\sigma_{a,T}^2/2}}{\sigma_{a,T}}
		\end{align*}
		by Lemma \ref{local lem}. Hence, in total, the error term is little `oh' of
		\[
		\frac{e^{h^2\sigma_{a,T}^2/2}}{\sigma_{a,T}}h\int_u^\infty e^{-hv}
		\int_u^v\dd w \dd v
		=
		\frac{e^{h^2\sigma_{a,T}^2/2}}{\sigma_{a,T}}\frac{e^{-hu}}{h}
		=\frac{e^{-V^2/2}}{V}\asymp \Phi(V)	
		\]
		as required, completing the proof. 
	\end{proof}
	
	It now remains to compute the mean square of $A_{h,w,J}(t)$ asymptotically. 
	
	\begin{prop}\label{AhwComputationProp}
		Suppose $h=o(1)$. Then uniformly in $w\in\mb{R}$ we have
		\[
		\frac{1}{T\|G^2\|_1}\int_{\mathscr G}|A_{h,w,J}(t)|^2\,\textup{d}t = 
		\frac{e^{h^2\sigma_{a,T}^2/2}}{\sigma_{a,T}\sqrt{2\pi}}
		\exp\bigg(-\frac{(w-h\sigma_{a,T}^2)^2}{2\sigma_{a,T}^2}\bigg)
		+o\bigg(\frac{e^{h^2\sigma_{a,T}^2/2}}{\sigma_{a,T}}\bigg)
		\]
	\end{prop}
	
	\begin{proof}
		We first work with the integral over the full interval $[T,2T]$, and show in the end that the integral over $\mathscr{G}^c$ is small compared to the full integral.
		
		The proof of Lemma \ref{local lem} up to the point of equation \eqref{diag a sum}, gives that 
		\begin{multline*}
			\frac{1}{T\|G^2\|_1}\int_T^{2T}|A_{h,w,J}(t)|^2\,\textup{d}t 
			=
			\frac{1}{\|G^2\|_1(2\pi)^2}\int_{\mb{R}^2}\widehat{G}
			(\tau_1)\overline{\widehat{G}(\tau_2)}e^{- i w (\tau_1-\tau_2)}
			\\\times(1+o(1))\prod_{p \leq T^{\beta}} I_0 \biggl(\frac{h+i(\tau_1-
				\tau_2)}{p^{1/2+a}}\biggr)\dd \tau_1 \dd \tau_2 +O(T^{-1+\epsilon})
		\end{multline*}
		Since $h=o(1)$ and $|\tau_1|,|\tau_2|\leqs 1/3$ we have $|h+i(\tau_1-\tau_2)|<1$. Hence, from the Taylor expansion, we have on letting $\tau=\tau_1-\tau_2$,  
		\begin{align*}
			\prod_{p \leq T^{\beta}} I_0 \biggl(\frac{h+i\tau}
			{p^{1/2+a}}\biggr)
			= &
			\prod_{p\leq T^{\beta}} \bigg(1+\frac{(h+i\tau)^2}{4p^{1+2a}} + 
			O\bigg(\frac{|h+i\tau|^2}{p^{2+4a}}\bigg)\bigg) 
			\\
			= & \exp\Big(\frac{\sigma_{a,T}^2}{2}(h^2+2hi\tau-\tau^2)\Big)
			\big(1+o(1)+O(|\tau|^2)\big)
		\end{align*}
		since $e^{-x}(1+x+O(x^2))=1+O(x^2)$ and $\prod_{p\leqs T^\beta}(1+O(|h+i\tau|^2p^{-2}))=1+O(|h+i\tau|^2)$. 
		Hence, the mean square over $[T,2T]$ is given by 
		\begin{align*}\label{awhComputeDiscussionSoFarShows}
			\frac{e^{h^2\sigma_{a,T}^2/2}}{(2\pi)^2\|G^2\|_1}&\int_{\mathbb{R}
				^2} \widehat{G}(\tau_1)\overline{\widehat{G}(\tau_2)}e^{-iw(\tau_1-
				\tau_2)}\exp \left(\frac{\sigma_{j,T,a}^2}{2}(2ih(\tau_1-\tau_2)-
			(\tau_1-\tau_2)^2)\right)\\
			&\qquad\qquad \times (1+o(1)+O(|\tau_1-\tau_2|^2)) \,\textup{d}
			{\tau_1}\textup{d}\tau_2 + O\left(T^{-1+\varepsilon}\right).
		\end{align*}	
		
		Trivially bounding the integrand and applying a change of variables, the error terms contribute
		\[
		o\bigg(\frac{e^{h^2\sigma_{a,T}^2/2}}{\sigma_{a,T}}\bigg)
		+O\bigg(\frac{e^{h^2\sigma_{a,T}^2/2}}
		{\sigma_{a,T}^3}\bigg).
		\]
		
		Let us thus focus on the main term. The integral here can be written as 
		\[
		\frac{1}{(2\pi)^2\|G^2\|_1}\int_{\mathbb{R}^2} 
		\widehat{G}(\tau_1)\overline{\widehat{G}(\tau_2)}f(\tau_1-
		\tau_2) \dd \tau_1 \dd \tau_2
		\]
		with 
		\[
		f(x)=e^{i(h\sigma^2-w)x-\sigma^2x^2/2},\qquad 
		\widehat{f}(y)=\frac{\sqrt{2\pi}}{\sigma}e^{-{(y+w-h\sigma^2)^2}/
			{2\sigma^2}}.
		\]
		Applying Fourier inversion to $f$ and interchanging integration orders 
		gives this as
		\[
		\frac{1}{2\pi\|G^2\|_1}\int_{\mathbb{R}}|G(y)|^2\widehat{f}
		(y)\dd y.
		\]
		Writing $\widehat{f}(y)=\widehat{f}(0)+\int_0^y\tfrac{d}{\dd x}\widehat{f}
		(x)\dd x =\widehat{f}(0)+O(|y|\sigma^{-2})$, which holds uniformly in $w$, and using $\int_\mb{R}|y|G(y)^2 \dd y<\infty$, this becomes 
		\[
		\frac{1}{\sigma_{a,T}\sqrt{2\pi}}\exp\biggl(-\frac{(w-h\sigma_{a,T}^2)^2}{2\sigma_{a,T}^2}\biggr) + O\left(\sigma_{a,T}^{-2}\right),
		\] 
		as desired. Thus, we arrive at 
		\[
		\frac{1}{T\|G^2\|_1}\int_T^{2T}|A_{h,w,J}(t)|^2\,\textup{d}t 
		=
		\frac{e^{h^2\sigma_{a,T}^2/2}}{\sigma_{a,T}\sqrt{2\pi}}\exp\biggl(-\frac{(w-
			h\sigma_{a,T}^2)^2}{2\sigma_{a,T}^2}\biggr)
		+
		o\bigg(\frac{e^{h^2\sigma_{a,T}^2/2}}{\sigma_{a,T}}\bigg).
		\]
		It now remains to estimate the contribution from the set $[T,2T]\backslash \mathscr{G}$.
		
		On this set we must have $|Q_{i,a}(t)|>B_i$ for at least one $0\leqs i\leqs J$. Applying the union bound, the integral over this set is then 
		\[
		\ll \sum_{i=0}^J \frac{1}{T}\int_T^{2T}|A_{h,w}(t)|^2\bigg|\frac{Q_{i,a}(t)}{B_i}\bigg|^{2r}\,\textup{d}t 
		\]
		for some $r=r_i\in\mb{N}$ to be chosen. 
		
		Consider the contribution from a single given $i$ term. Write 
		\begin{equation}\label{Q expression}
		Q_{i,a}(t)^{r}=r!\sum_{\substack{p|m\implies T_{i-1}<p\leqs T_i\\\Omega(m)=r}}\frac{g(m)}{m^{1/2+a+it}}.
		\end{equation}
		Then expanding the square, taking diagonals, and factorising 
		\begin{multline}\label{mixed mega bastard}
			\frac{1}{T}\int_T^{2T}|A_{h,w}(t)|^2|{Q_{i,a}(t)}|
			^{2r}\,\textup{d}t 
			=
			\frac{1}{(2\pi)^2}\int_{\mb{R}^2}\widehat{G}(\tau_1)
			\overline{\widehat{G}(\tau_2)}e^{-iw(\tau_1-\tau_2)}
			\\ 
			\times
			\bigg(\prod_{\substack{j=0\\j\neq i}}^J \sideset{}{^{(j)}}\sum_{n}
			\frac{a(n,n)}
			{n^{1+2a}}
			\bigg)
			r!^2\sideset{}{^{(i)}}\sum_{\substack{m_{1}n_{1}=m_{2}n_{2}\\
					\Omega(m_{1})=\Omega(m_{2})=r}}
			\frac{a(n_1,n_2)g(m_1)g(m_2)}{(m_1m_2n_1n_2)^{1/2+a}}
			\dd \tau_1 \dd \tau_2 +O(r!^2T^{-1+\epsilon})
		\end{multline}
		where the index $(j)$ in the summation denotes a sum over only those 
		integers whose prime factors lie in $[T_{j-1},T_j]$. At most, we will choose $r\ll \log_2 T$ so that the error term is $o(1)$. Also, needless to say, we will choose $r$ such that $Q^r$ is a short Dirichlet polynomial, so that the diagonals indeed give the dominant contribution in the above. 
		
		Let 
		\[
		P_i=\sum_{T_{i-1}<p\leqs T_i}\frac{1}{p}.
		\]
		From the proof of Lemma \ref{local lem}, 
		\begin{equation}\label{first factor}
			\prod_{\substack{j=0\\j\neq i}}^J \sideset{}{^{(j)}}\sum_{n}\frac{a(n,n)}
			{n^{1+2a}}
			\ll e^{h^2\sigma_{T,a}^2/2}e^{-\sigma_{T,a}^2(\tau_1-
				\tau_2)^2/2}\exp(P_i).
		\end{equation}
		since $h, |\tau_j|\leqs 1/3$. It will now suffice to find a summable saving from the remaining factors. Our argument for this follows very similar lines to \cite{HRS}, Section 6.
		
		The remaining factors are given by   
		\[
		r_i!^2\sideset{}{^{(i)}}\sum_{\substack{m_{1}n_{1}=m_{2}n_{2}\\
				\Omega(m_{1})=\Omega(m_{2})=r}}
		\frac{a(n_1,n_2)g(m_1)g(m_2)}{(m_1m_2n_1n_2)^{1/2+a}}
		=
		r!^2
		\sideset{}{^{(i)}}\sum_{\substack{d, m_1,m_2\\(m_1,m_2)=1\\
				\Omega(dm_1)=\Omega(dm_2)=r}}
		\frac{g(dm_1)g(dm_2)}{(dm_1m_2)^{1+2a}}
		\sideset{}{^{(i)}}\sum_{\ell}\frac{a(\ell m_2,\ell m_1)}{\ell^{1+2a}}
		\]
		after grouping $m_1,m_2$ in an outer sum in terms of their gcd $d$, and solving the inner equation $m_1n_1=m_2n_2$ as $n_1=\ell m_2$, $n_2=\ell m_1$ with $\ell\geqs 1$. 
		
		Trivially bounding the inner sum; 
		\begin{equation}\label{inner sum}
			\sideset{}{^{(i)}}\sum_{\ell}\frac{a(\ell m_2,\ell m_1)}{\ell^{1+2a}}
			\ll 
			\sideset{}{^{(i)}}\sum_{\ell}
			\frac{g(\ell)^2(h+|\tau_1|+|\tau_2|)^{2\Omega(\ell)+\Omega(m_1)+
					\Omega(m_2)}}{\ell^{1+2a}}
			\ll
			\exp(P_i)
		\end{equation}
		uniformly in $m_1,m_2$ since $g(\ell m)\leqs g(\ell)$ and, again, $h,|\tau_j|\leqs 1/3$. Applying the sharper estimate $g(dm)\leqs g(d)g(m)$, which follows on considering prime powers $p^{k+l}$ and the bound $\binom{k+l}{k}\geqs 1$, the outer sum is 
		\[
		\ll r!^2 \sum_{k=0}^{r}\,\,\sideset{}{^{(i)}}\sum_{\Omega(d)=k}\frac{g(d)}{d}
		\bigg(\,\,\,\,\,\,\sideset{}{^{(i)}}\sum_{\Omega(n)=r-k} \frac{g(n)}{n}\bigg)^2
		\ll
		r!^2 \sum_{k=0}^{r}\,\,\frac{P_i^k}{k!}
		\bigg(\frac{P_i^{r-k}}{(r-k)!}\bigg)^2
		=
		r! P_i^r \sum_{k=0}^{r}\binom{r}{k}\frac{P_i^{r-k}}{(r-k)!}.
		\]
		Since $\binom{r}{k}\leqs 2^r$ and $\sum_{k=0}^{r}{P_i^{r-k}}/{(r-k)!}\leqs \exp(P_i)$, this is 
		\[
		\ll 2^r r! P_i^r \exp(P_i).
		\]
		
		Combining this with \eqref{inner sum} and \eqref{first factor} in \eqref{mixed 
			mega bastard} and computing the $\tau_j$ integrals we acquire
		\[
		\frac{1}{T}\int_T^{2T}|A_{h,w}(t)|^2\bigg|\frac{Q_{i,a}(t)}{B_i}\bigg|^{2r}\,\textup{d}t 
		\ll 
		\frac{e^{h^2\sigma_{T,a}^2/2}}{\sigma_{T,a}}
		\cdot
		\frac{2^r r! P_i^r \exp(3P_i)}{B_i^{2r}}.
		\] 
		When $i=0$, recalling that $B_0=C_0\log\log T$ and $P_0\leqs (1+o(1))\log_2 T$, we take $r_0=\log\log T$ to see that the second factor on the right is $\ll (\log T)^{-A}$ on taking $C_0$ sufficiently large. Note that in this case $T_0^r=T^{o(1)}$ so $Q_{i,a}(t)^r$ is indeed a short Dirichlet polynomial, as required.
		
		When $1\leqs i\leqs J$, we have $B_i=\beta_i^{-3/4}$ and $P_i\leqs 1+o(1)$ so that the second factor is $\ll e^{-c\beta_i^{-1}\log(1/\beta_i)}$ for some $c>0$ on choosing $r=\varepsilon \beta_i^{-1}$. Again, with this choice $Q^r$ is a short Dirichlet polynomial; of length $T_i^{r_i}=T^{\varepsilon}$. Hence, 
		\[
		\frac{1}{T}\int_{[T,2T]\backslash \mathscr{G}}|A_{h,w}(t)|^2 \dt
		\ll
		\frac{e^{h^2\sigma_{T,a}^2/2}}{\sigma_{T,a}}
		\bigg((\log T)^{-A}+\sum_{i=1}^J e^{-c\beta_i^{-1}\log(1/\beta_i)}\bigg)
		\]
		and the term in parentheses is $o(1)$, as required. This completes the proof.
	\end{proof}
	
	Combining  \Cref{AhwComputationProp} in \Cref{radziwillTransitionez}
	we find that 
	\begin{align*}
		\frac{1}{T}\textup{meas}\{t \in \mathscr{G} : \mc{P}_{J,a}(t)>u\}
		= &
		\int_{u}^\infty e^{-hw} \bigg(
		\frac{e^{h^2\sigma_{a,T}^2/2}}{\sigma_{a,T}\sqrt{2\pi}}\exp\bigg(-\frac{(w-h\sigma_{a,T}^2)^2}
		{2\sigma_{a,T}^2}\bigg)	
		+o\bigg(\frac{e^{h^2\sigma_{a,T}^2/2}}{\sigma_{a,T}}\bigg)\bigg) dw
		\\
		= &(1+o(1))\Phi(V)	
	\end{align*}
	after a short computation recalling that $h=V/\sigma_{a,T}$ and $u= V\sigma_{a,T}$. This completes the proof of \Cref{lem:upper-prime}.
	
	
	\section{Proof of the upper bound}\label{upper sec}
	The goal of this section is to prove the upper bound in Theorem \ref{mainTheorem}. We first state a lemma and two main propositions and then show how to deduce the upper bound from them. 
	As before, let $V=V(T)\geqs 1$ satisfy $V=o(\sigma_T)$. In this section we take a specific choice of $\beta$, namely	
	$$
	\beta=\left(\frac{V}{\sigma_T}\right)^{1/8}.
	$$
	Similarly to the proof of Proposition \ref{AhwComputationProp}, to capture the condition $|Q_j(t)|>B_j$ we utilise the function
	$$
	W_j(t)=
	\left|\frac{Q_j(t)}{B_j}\right|^{2\lfloor B_j/100\rfloor}.
	$$
	In addition to \Cref{lem:upper-prime}, we require the following three results.

	\begin{lem}\label{excep set lem}We have 
		$$
		\operatorname{meas}([T,2T]\setminus\mathscr G_0)
		\ll T(\log T)^{-10}.
		$$
	\end{lem}
	
	\begin{prop}
		\label{lem:upper-second}
		Uniformly for $0\le j\le J$, $w\in\mathbb R$, and $0\le h\le1$,
		$$
		\frac1T
		\int_{\mathscr G_j\cap\{w<\mathcal P_j\le w+1\}}
		|\zeta(\tfrac12+it)|^2e^{(h-2)\mathcal P_j(t)} \dt
		\ll
		\frac{e^{h^2\sigma_T^2/2}}{\beta_j\sigma_T}.
		$$
		For $0\le j<J$, we also have
		$$
		\frac1T
		\int_{\mathscr G_j\cap\{w<\mathcal P_j\le w+1\}}
		|\zeta(\tfrac12+it)|^2e^{(h-2)\mathcal P_j(t)}
		W_{j+1}(t) \dt
		\ll
		e^{-cB_{j+1}\log B_{j+1}}
		\frac{e^{h^2\sigma_T^2/2}}{\beta_j\sigma_T},
		$$
		where $c>0$ is an absolute constant.
	\end{prop}
	
	\begin{prop}
		\label{lem:upper-prime-insertion}
		Uniformly for $0\le j<J$, $w\in\mathbb R$, and $0\le h\le1$,
		$$
		\frac1T
		\int_{\mathscr G_j\cap\{w<\mathcal P_j\le w+1\}}
		e^{h\mathcal P_j(t)}W_{j+1}(t) \dt
		\ll
		e^{-cB_{j+1}\log B_{j+1}}
		\frac{e^{h^2\sigma_T^2/2}}{\sigma_T},
		$$
		where $c>0$ is an absolute constant.
	\end{prop}
	
	\begin{proof}[Proof of the upper bound in Theorem \ref{mainTheorem}]
		As usual, put $u=V\sigma_T$ and $h=V/\sigma_T$, so that 
		$0<h<1$ for sufficiently large $T$. Let
		\[
		\mc{X}=\log|\zeta(\tfrac12+it)|.
		\]

		We start from the following set-theoretic inclusion.
		\begin{align*}
			\{\mathcal X>V\sigma_T\}\subseteq{}&
			([T,2T]\setminus\mathscr G_0)
			\cup
			\Bigl[
			\mathscr G\cap
			\bigl(\{\mathcal P_J>V\sigma_T\}
			\cup\{\mathcal P_J\le V\sigma_T,\ \mathcal X>V\sigma_T\}  
			\bigr)
			\Bigr]
			\\
			&\cup\bigcup_{j=0}^{J-1}\Bigl[
			(\mathscr G_j\setminus\mathscr G_{j+1})\cap
			\bigl(\{\mathcal P_j>V\sigma_T\}
			\cup\{\mathcal P_j\le V\sigma_T,\ \mathcal X>V\sigma_T\}
			\bigr)
			\Bigr].
		\end{align*}
		Then we take measures everywhere and use subadditivity. The first measure is $\ll T(\log T)^{-10}$ by \Cref{excep set lem}, and thus less than our target bound after normalising by $T^{-1}$.  
		
		In the second set we have 
		\[
		\frac{1}{T}\textup{meas}(\mathscr G\cap\{\mathcal 
		P_J>V\sigma_T\})
		=
		(1+o(1))\Phi(V)
		\]
		by Proposition \ref{lem:upper-prime}.
		For the part of the second set involving $\mathcal{X}>V\sigma_T$, we apply Chernoff in the form $$1\leqs e^{-2V\sigma_T}|\zeta(\tfrac12+it)|^2= e^{-2V\sigma_T}|\zeta(\tfrac12+it)|^2 e^{(h-2)\mathcal{P}_J(t)}e^{(2-h)\mathcal{P}_J(t)}.$$
		This gives 
		\begin{align*}
			\frac{1}{T}\textup{meas}( &
			\mathscr G\cap\{\mathcal P_J\le V\sigma_T,\ \mathcal 
			X>V\sigma_T\}) 
			\\
			\leqs 
			\, \, &  \sum_{n=-\infty}^{\lceil 
			V\sigma_T \rceil} e^{-2V\sigma_T+(2-h)(n+1)}
			\frac{1}{T}\int_{\mathscr G\cap\{n<\mathcal P_J\le n+1\}}
			|\zeta(\tfrac12+it)|^2e^{(h-2)\mathcal P_J(t)}\dt \\
			\ll
			\,\,&\frac{e^{-2V\sigma_T}
			e^{h^2\sigma_T^2/2}}{\beta\sigma_T} 
			\sum_{n=-\infty}^{\lceil V\sigma_T \rceil} 
			e^{(2-h)(n+1)} 
			\ll 
			\frac{e^{-hV\sigma_T} e^{h^2\sigma_T^2/2}}
			{\beta\sigma_T},
		\end{align*}
		by \Cref{lem:upper-second}. But since $h=V/\sigma_T$, we have 
		\[
		\frac{e^{-hV\sigma_T} e^{h^2\sigma_T^2/2}}
		{\beta\sigma_T}
		=
		\frac{e^{-V^2/2}}{\beta\sigma_T}=o(\Phi(V)),
		\]
		where we have used $\Phi(V)\asymp e^{-V^2/2}/V$ along with 
		$V=o(\sigma_T)$ and $\beta=({V}/{\sigma_T})^{1/8}$. 
		
		What remains is to estimate $$\textup{meas}\bigg(\bigcup_{j=0}
		^{J-1}\Bigl[
		(\mathscr G_j\setminus\mathscr G_{j+1})\cap
		\bigl(\{\mathcal P_j>u\}
		\cup\{\mathcal P_j\le u,\ \mathcal X>u\}\bigr)
		\Bigr]\bigg).$$
		We proceed along the lines of the estimation of the measure of the previous set, choosing $h$ as before. For the set involving $\mc{P}_j>u$, we have
		\[
		\frac{1}{T}\textup{meas}\Big((\mathscr G_j\setminus\mathscr 
		G_{j+1})\cap\{\mathcal P_j>u\}\Big)
		\leqs e^{-hu}\sum_{n\geqs 0}e^{-hn} \frac{1}{T} \int_{\mathscr{G}_j:n+u<\mc{P}_j\leqs n+u+1}e^{h\mc{P}_j(t)}W_{j+1}(t) \dt
		\]
		and apply \Cref{lem:upper-prime-insertion}. Note that the sum $\sum_{n\geq0}e^{-hn}\ll1/h$ gives an additional factor $1/h$. For the set involving $\mc{X}>u$ we proceed as before, applying \Cref{lem:upper-second}. In this way, we arrive at the bound 
		\[
		\ll \biggl(\frac{e^{-V^2/2}}{h\sigma_T}\sum_{j=0}^{J-1} e^{-cB_{j+1}\log B_{j+1}} + \frac{e^{-V^2/2}}{\sigma_T} \sum_{j=0}^{J-1} \frac{1}{\beta_j}e^{-cB_{j+1}\log B_{j+1}}\biggr) = o(\Phi(V)),
		\]
		 where we used $h\sigma_T=V$ and that both sums over $j$ are $o(1)$. Indeed, $\beta_j^{-1}\leq eB_{j+1}^{4/3}$, and the $B_j$ grow geometrically when read backwards with $B_J\to\infty$. 
		 
		 Thus, we arrive at 
		 \begin{equation}\label{final meas}
		 \frac{1}{T}\textup{meas}\Big(\Big\{t\in[T,2T]:\log|\zeta(\tfrac12+it)|>V\sigma_T\Big\}\Big)
		 \leqs 
		 (1+o(1))\Phi(V)
		 \end{equation}
		 and it only remains to replace $\sigma_T$ by $\sqrt{\tfrac12\log\log T}$. But since 
		 \[
		 \sigma_T^2\sim \frac12\log\log T+\frac12\log \beta< \frac12\log\log T
		 \]
		 for $T$ sufficiently large, our desired measure is less than the left hand side of \eqref{final meas}, completing the proof. 
	\end{proof}
	
	\subsection{Proof of \Cref{excep set lem}} 
	For simplicity, write $L=\log\log T$. By a standard high moments lemma (see e.g \cite[Lemma 3]{Soundararajan}), Chebyshev, Mertens, and the definition of $\mathscr{G}_0$, we have for $k\leq L^2/2$ that 
	\[
	\textup{meas}([T,2T] \backslash \mathscr{G}_0) \ll (C_0\log\log T)^{-2k}\int_{T}^{2T} \left|Q_0(t)\right|^{2k} \dt \ll T k! \biggl(\frac{L-2\log L + O(1)}{C_0^2 L^2}\biggr)^k. 
	\]
	We now choose $k=\lceil C_0^2 L \rceil$, which satisifes $k\leq L^2/2$ when $T$ is sufficiently big. Applying Stirling's formula, $k! \ll k^{k+1/2}e^{-k}$, gives the desired conclusion for $C_0 > \sqrt{10}$, which we can assume since $C_0$ can be chosen sufficiently large.
	
	\subsection{Proof of \Cref{lem:upper-second}} 
	We prove the first item, then explain how the proof can be extended in a straight forward way to also prove the second item. 
	
	We start with applying \Cref{DP approx lem}, which gives 
	\[
	\frac{1}{T}\int_{t \in \mathscr{G}_j : w < \mathcal{P}_j \leq w+1} |\zeta(\tfrac12+it)|^2e^{(h-2)\mathcal{P}_j(t)}\dt 
	\ll 
	\frac{1}{T}\int_T^{2T} |\zeta(\tfrac12+it)|^2|A_{h-2,w,j}(t)|^2 \dt.
	\]
	 Opening up $|A|^2$ and interchanging the order of integration, we find that we have to estimate
	\begin{equation}\label{lem upper second full integral expansion}
		\frac{1}{(2\pi)^2}\int_{\mb{R}^2}\widehat{G}(\tau_1)\overline{\widehat{G}(\tau_2)}e^{- i w (\tau_1-\tau_2)}\left(\frac{1}{T}\int_T^{2T}|\zeta(\tfrac12+it)|^2 D_{\tau_1,\tau_2,h-2,j}(t) \dt \right) \dd \tau_1 \dd \tau_2.
	\end{equation}
	
	Let us focus in on the integral in $t$. By the definition of $D$, it is equal to 
	\[
	\sum_{m,n \geq 1} \frac{a_{\tau_1,\tau_2,h-2,j}(m,n)}{\sqrt{mn}}\frac{1}{T}\int_T^{2T} |\zeta(\tfrac12+it)|^2 \left(\frac{m}{n}\right)^{-it} \dt.
	\]
	A formula for the inner integral can be found in \cite[Lemma 4]{RS CLT}. Their theorem is stated for $1/2<\sigma \leq 1$, but since their error term is uniform in $\sigma$, we can let $\sigma \downarrow 1/2$. The two poles at $\sigma=1/2$ in their formula cancel each other and give
	\begin{equation}\label{twisted zeta moment formula}
		\frac{1}{T}\int_T^{2T} |\zeta(\tfrac12+it)|^2\left(\frac{m}{n}\right)^{-it} \dt 
		= 
		\frac{\sqrt{mn}}{[m,n]}\log \biggl(\frac{CT(m,n)^2}{mn}\biggr) + 
		O_{\varepsilon} ( T^{-1/2+\varepsilon} \min(m,n) ),
	\end{equation}
	where $C=2e^{2\gamma-1}\pi^{-1}$. 
	
	First, we use the divisor bound $a_{\tau_1,\tau_2,h,j}(m,n) \ll m^{\varepsilon}n^{\varepsilon}$ to obtain 
	\[
	T^{-1/2+\varepsilon}\sum_{m,n \geq 1} \frac{|a_{\tau_1,\tau_2,h-2,j}(m,n)|\min(m,n)}{\sqrt{mn}} 
	\ll
	T^{-1/2+\varepsilon}\sum_{1\leq m,n \leq T^{\beta^{1/4}}} \frac{\min(m,n)}{(mn)^{1/2-\varepsilon}} \ll T^{-1/2+\varepsilon},
	\]
	since $\beta = o(1)$. Thus we can focus our attention on the main term in (\ref{twisted zeta moment formula}).
	
	Multiplicativity will simplify the computations later - we introduce this by an application of Cauchy's integral formula on the $\log$-factor. Indeed, it gives 
	\[
	\log \biggl(\frac{CT(m,n)^2}{mn}\biggr)
	= 
	\frac{1}{2\pi i}\oint_{|z|=\frac{1}{\log T}} \biggl(\frac{CT(m,n)^2}{mn}\biggr)^z \frac{\textup{d}z}{z^2}.
	\]
	Now, we go back to (\ref{lem upper second full integral expansion}) and insert the evaluated $t$-integral. Upper bounding the contour integral trivially, (\ref{lem upper second full integral expansion}) is $\ll$
	\begin{align*}
		&\max_{|z|=(\log T)^{-1}} (\log T)\left|\frac{1}{(2\pi)^2} 
		\int_{\mb{R}^2}\widehat{G}(\tau_1)\overline{\widehat{G}(\tau_2)}e^{-i w (\tau_1-\tau_2)} 
		\sum_{m,n \geq 1} \frac{a_{\tau_1,\tau_2,h-2,j}(m,n)}{[m,n]}\left(\frac{(m,n)^2}{mn}\right)^z	\dd \tau_1 \dd \tau_2 \right|
	\\
		 & \qquad\qquad +O(T^{-1/2+\varepsilon}).
	\end{align*}
	
	Let us evaluate the sum in $m,n$. Using the explicit formula (\ref{a explicit formula for any m n}) for $a_{\tau_1,\tau_2,h-2,j}(m,n)$ we have 
	\begin{align}\label{innerTIntegralSumExpansion}
		&\sum_{m,n \geq 1} \frac{a_{\tau_1,\tau_2,h-2,j}(m,n)}{[m,n]}\left(\frac{(m,n)^2}{mn}\right)^z \\
		= &\sum_{m,n\geq 1} \frac{g(m)g(n)}{[m,n]}\left(\frac{(m,n)^2}{mn}\right)^z 
		\prod_{i=0}^j \gamma_{K_i,\Omega(m_i)+\Omega(n_i)} \biggl(\frac{h-2}{2}+{i\tau_1},\frac{h-2}{2}-i\tau_2\biggr) \nonumber.
	\end{align}
	Since $m_i$, $m_j$ have disjoint prime factorisations for $i\neq j$, we may move the product outside, so we only have to estimate the contribution at each $i$. Write 
	\[
	{\sum_{m_i,n_i}} \frac{g(m_i)g(n_i)}{[m_i,n_i]} \biggl(\frac{(m_i,n_i)^2}{m_in_i}\biggr)^z\gamma_{K_i,\Omega(m_i)+\Omega(n_i)} \biggl(\frac{h-2}{2}+{i\tau_1},\frac{h-2}{2}-i\tau_2\biggr)
	\]
	for this contribution. 
	
	To restore multiplicativity we need to remove the $K_i$-restriction in the $\gamma$-factor. Write 
	\[\widetilde{\alpha_1}=\frac{h-2}{2}+i\tau_1, \qquad \widetilde{\alpha_2} = \frac{h-2}{2}-i\tau_2,\] 
	and 
	\[
	\gamma_{K_i,\Omega(m_i)+\Omega(n_i)}(\widetilde{\alpha_1},\widetilde{\alpha_2})
	= 
	2^{-\Omega(m_i)-\Omega(n_i)}(\widetilde{\alpha_1}+\widetilde{\alpha_2})^{\Omega(m_i)+\Omega(n_i)} + \mathcal{E}(K_i,m_i,n_i,\widetilde{\alpha_1},\widetilde{\alpha_2}).
	\]
	To bound the last term we use Rankin's trick in the form 
	$\mathds{1}_{\Omega(m_i) +\Omega(n_i) > K_i} \leq e^{\Omega(m_i)+\Omega(n_i)-K_i}$, 
	it gives that 
	\[
	|\mathcal{E}(K_i,m_i,n_i,\widetilde{\alpha_1},\widetilde{\alpha_2})| \leq 2^{-K_i}e^{-K_i} e^{\Omega(m_i)+\Omega(n_i)} (|\widetilde{\alpha_1}|+|\widetilde{\alpha_2}|)^{\Omega(m_i)+\Omega(n_i)}.
	\]
	
	Since $0\leq h \leq 1,|\tau_1|+|\tau_2|\leq 2/3$, and the fact that the completed coefficients are multiplicative now, a short calculation with Rankin, similar to (\ref{main vs error}) and using $\Re(z)\leqs |z|=1/\log T$, gives a relative error of $O(e^{-K_i/2})$. As before, the error remains bounded after we take the product over $0\leq i \leq j$ since $\sum_{i\leq j} \exp(-K_i/2) = o(1)$. This yields
	\begin{align}\label{afterRankinZetaTwistedMoment}
		&{\sum_{m,n}} \frac{g(m)g(n)}{[m,n]} \left(\frac{(m,n)^2}{mn}\right)^z\prod_{i=0}^j\gamma_{K_i,\Omega(m_i)+\Omega(n_i)}(\widetilde{\alpha_1},\widetilde{\alpha_2}) \\
		\ll \, \, \, &\prod_{p\leq T_{j}}\bigg| \sum_{u,v\geq 0} \frac{1}{u!v!p^{\max(u,v)+z|u-v|}}\left(\frac{\widetilde{\alpha_1}+\widetilde{\alpha_2}}{2}\right)^{u+v} \bigg|\nonumber. 
	\end{align}
		
	In the sum inside the product, the only tuples that matter are $(u,v)=(0,0),(1,0),(0,1)$ and $(1,1)$ since the rest contribute converging factors $1+O(p^{-2})$. Thus, putting (\ref{afterRankinZetaTwistedMoment}) into (\ref{lem upper second full integral expansion}), we get that
	
	\begin{align*}
		&\frac{1}{(2\pi)^2}\int_{\mb{R}^2}\widehat{G}(\tau_1)\overline{\widehat{G}(\tau_2)} e^{- i w (\tau_1-\tau_2)}
		\left(\frac{1}{T}\int_T^{2T}|\zeta(\tfrac12+it)|^2 D_{\tau_1,\tau_2,h-2,j}(t) \dt \right) \dd \tau_1 \dd \tau_2 \\
		\ll \, \, &\max_{|z|=(\log T)^{-1}}\frac{(\log T)}{(2\pi)^2} \int_{\mb{R}^2} |\widehat{G}(\tau_1)||\overline{\widehat{G}(\tau_2)}|\prod_{p\leq T_j} \bigg|1+\frac{2}{p^{1+z}}\left(\frac{\widetilde{\alpha_1}+\widetilde{\alpha_2}}{2}\right) + \frac{1}{p}\left(\frac{\widetilde{\alpha_1}+\widetilde{\alpha_2}}{2}\right)^2\bigg| \dd \tau_1 \dd \tau_2
	\end{align*}
	
	Now, to bound the Euler product we use that for any complex number $w$, we have 
	$|1+w|^2 = 1+2\Re (w)+|w|^2 \leq \exp(2\Re(w)+|w|^2)$. Using this, the following uniform asymptotic
	$\sum_{p\leq T^{\beta_j}} \frac{1}{p^{1+z}} = \sum_{p \leq T^{\beta_j}} \frac{1}{p} + O(\beta_j)$ for $|z|=\frac{1}{\log T}$
	, and the definition of $\sigma_{T,j}$, 
	the Euler product can thus be bounded by
	\[
	\ll \exp\left(\Re \left[2\left(\widetilde{\alpha_1}+\widetilde{\alpha_2}\right)\sigma_{T,j}^2 + 
	\frac{1}{2}\left(\widetilde{\alpha_1}+\widetilde{\alpha_2}\right)^2\sigma_{T,j}^2\right]\right) 
	=
	\exp\left(\sigma_{T,j}^2\left(\frac{h^2}{2}-2 - \frac{(\tau_1-\tau_2)^2}{2}\right)\right),
	\]
	and hence (\ref{lem upper second full integral expansion}) is finally upper bounded by
	\begin{align*}
		&\ll (\log T)\exp\left(\sigma_{T,j}^2\left(\frac{h^2}{2}-2\right)\right) \int_{-1/3}^{1/3}\int_{-1/3}^{1/3} \exp\left(-\sigma^2_{T,j}\frac{(\tau_1-\tau_2)^2}{2}\right) \, \dd \tau_1 \dd \tau_2 \\
		&\ll (\log T)\exp\left(\sigma_{T,j}^2\left(\frac{h^2}{2}-2\right)\right)\frac{1}{\sigma_{T,j}} \\
		&\ll \frac{e^{h^2\sigma_{T}^2/2}}{\beta_j\sigma_{T}},
	\end{align*}
	after applying Mertens and the definition of $\sigma_{T,j}$. This is exactly the desired bound.
	
	Now we turn to the second item in the proposition. We note that $W_{j+1}$ is a short Dirichlet polynomial with coefficients $\ll n^\varepsilon$, so that we can essentially assume orthogonality. Then, following the same lines of proof, we see that since $A_{h-2,w,j}$ and $W_{j+1}$ contain disjoint sets of primes, that after passing through the integral, the resulting arithmetic sum splits for each fixed $z$. 
	A version of this observation is also recorded explicitly in \cite[Eq.s (4) and (5)]{HRS}. Thus, on writing $r=\lfloor B_{j+1}/100 \rfloor$, we end up with the following sum to evaluate (uniformly for $|z|=(\log T)^{-1}$):
	\[
	\biggl(\sum_{m,n\geq 1} \frac{a_{\tau_1,\tau_2,h-2,j}(m,n)}{[m,n]} \left(\frac{(m,n)^2}{mn}\right)^z \biggr) \times \biggl(\frac{(r!)^2}{B_{j+1}^{2r}} \sum_{\substack{p\mid mn \implies T_{j}<p\leq T_{j+1}, \\ \Omega(m)=\Omega(n)=r}} \frac{g(m)g(n)}{[m,n]} \left(\frac{(m,n)^2}{mn}\right)^z \biggr). 
	\]
	
	The first factor was dealt with in the earlier part of this proof. For the second factor we follow the method outlined in the equation under (\ref{inner sum}). In our current case, there is also a twist by $((m,n)^2/mn)^z$ in this sum. However since $|z|=(\log T)^{-1}$ and the Dirichlet polynomials are short, we have uniformly in $m,n$ that $|((m,n)^2/mn)^z| \ll 1$. Using that $\beta_{j+1}\leq e\beta_j$, Mertens gives $P_{j+1}\leqs 1+o(1)$ for $j\geqs 0$. Thus we get that the remaining factor coming from $W_{j+1}$ is $\ll$ 
	\begin{align*}
		\frac{(r!)^2}{B^{2r}_{j+1}}
		\sum_{\substack{\Omega(m)=\Omega(n)=r, \\ p \mid mn \implies T_{j}<p\leq T_{j+1}}}
		\frac{g(m)g(n)}{[m,n]} 
		&\ll 
		\frac{(r!)^2}{B^{2r}_{j+1}} 
		\sum_{k=0}^r\sum_{\substack{\Omega(d)=k, \\ p \mid d \implies T_{j}<p\leq T_{j+1}}} \frac{g(d)}{d} 
		\biggl(\sum_{\substack{\Omega(n)={r-k}, \\ p \mid n \implies T_{j}<p\leq T_{j+1}}} \frac{g(n)}{n} \biggr)^2 \\
		&\ll 2^rP_{j+1}^r\frac{r!}{B_{j+1}^{2r}} \exp(P_{j+1}) \\
		&\ll e^{-cB_{j+1}\log B_{j+1}},
	\end{align*}
	after using Stirling and inserting our choice of $r$.
	
	\subsection{Proof of \Cref{lem:upper-prime-insertion}} 
	
	The proof of this proposition is similar to the preceding proof, and in fact easier. \Cref{DP approx lem} gives that 
	\[\frac{1}{T}\int_{\mathscr{G}_j \cap \{w < \mathcal{P}_j \leq w+1\}} e^{h\mathcal{P}_j(t)}W_{j+1}(t) \, \textup{d}t 
	\ll 
	\frac{1}{T}\int_T^{2T} |A_{h,w,j}(t)|^2 W_{j+1}(t)\, \textup{d}t.
	\] 
	As before, by independence (e.g. see formula (16) of \cite{HeapSound}) this factorises as
	\[
	\ll
	\frac{1}{T}\int_T^{2T} |A_{h,w,j}(t)|^2 \, \textup{d}t
	\cdot
	\frac{1}{T}\int_T^{2T}W_{j+1}(t)\, \textup{d}t
	\ll
	\frac{e^{\sigma_T^2h^2/2}}{\sigma_T}\cdot  \frac{1}{T}\int_T^{2T}W_{j+1}(t)\, \textup{d}t
	\]
	 by \Cref{local lem} and the properties of $\sigma_{T,j}$. Since $W_{j+1}(t)$ is short, setting $r=\lfloor B_{j+1}/100\rfloor$ we have 
	 \[
	 \frac{1}{T}\int_T^{2T}W_{j+1}(t)\, \textup{d}t
	 \sim
	 B_{j+1}^{-2r}\sum_{\substack{p|n\implies T_j<p\leqs T_{j+1}\\\Omega(n)=r}}\frac{r!^2g(n)^2}{n}
	 \]
	  after applying \eqref{Q expression}. Since $g(n)\leqs 1$ this is
	  \[
	  \leqs 
	  r!B_{j+1}^{-2r}\sum_{\substack{p|n\implies T_j<p\leqs T_{j+1}\\\Omega(n)=r}}\frac{r!g(n)}{n}
	  =
	  r!B_{j+1}^{-2r}\bigg(\sum_{T_j<p\leqs T_{j+1}}\frac{1}{p}\bigg)^r
	  \]
	  and then a short computation with Stirling's formula along with the bound $P_{j+1}\leqs 1+o(1)$ for $j\geqs 0$ gives that this is $\ll e^{-cB_{j+1}\log B_{j+1}}$, as desired.

	\section{Proof of the lower bound}\label{lower sec}
	
	\subsection{Analytic preparations and shifting off the critical line} Our first aim is to shift off the critical line, since lower bounds are easier in this region. For this purpose, 
	rather than working directly with the measure, we consider its 
	integral. For a given function $Z$, define 
	\[
	J_Z(u)=\int_u^\infty \frac{1}{T}\mathrm{meas}
	\Big(\Big\{t\in[T,2T]:Z(t)>v\Big\}\Big) \dd v.
	\]
	Equivalently, since $\int_u^\infty \mathds{1}_{Z(t)>v} \dd v=(Z(t)-u)_+$, this can be expressed as the so-called stop-loss transform:
	\[
	J_Z(u)=\frac{1}{T}\int_{T}^{2T}(Z(t)-u)_+ \dt.
	\]
	Working with this quantity gives additional analytic benefits whilst allowing us to recover the measure through differentiation or, in practice, finite differencing. 
	
	Indeed, let 
	\[
	J_G(u)=J_{G,\sigma}(u)=\int_u^\infty \Phi(v/\sigma) \dd v
	\]
	be the transform of the Gaussian $\Phi(V)=\tfrac{1}{\sqrt{2\pi}}\int_V^\infty e^{-x^2/2}\dd x$ with a given variance $\sigma^2\to\infty$ with $T$. The following is an appropriate ``differentiation" lemma.
	\begin{lem}\label{J gauss lem}
		Let $u=V\sigma$, and suppose 
		\[
		J_Z(u)=(1+o(1))J_G(u)
		\]
		uniformly for $1\leq V = o(\sigma)$ as $T\to\infty$. Then
		\[
		\frac{1}{T}\mathrm{meas}
		\Big(\Big\{t\in[T,2T]:Z(t)>V\sigma\Big\}\Big)\geqs (1+o(1))\Phi(V). 
		\]
	\end{lem} 
	\begin{proof}
		Denote the $o(1)$ term in the assumed asymptotic by $\varepsilon_T>0$, so that 
		\[
		(1-\varepsilon_T)J_G(u)\leqs J_Z(u)\leqs (1+\varepsilon_T)J_G(u).
		\]
		From the identity 
		\[
		0\leqs (Z-u)_+-(Z-u-w)_+\leqs w\mathds{1}_{Z>u},
		\]
		valid for any $w> 0$ to be chosen, we have 
		\begin{align*}
			\frac{1}{T}\mathrm{meas}
			\Big(\Big\{t\in[T,2T]:Z(t)>u\Big\}\Big)
			\geqs &
			\frac{J_Z(u)-J_Z(u+w)}{w}
			\\
			\geqs &
			\frac{J_G(u)-J_G(u+w)}{w}-\varepsilon_T \frac{J_G(u)+J_G(u+w)}{w}.
		\end{align*}
		It thus suffices to show that there exists a choice of $w$, sufficiently small, such that the first term is $(1+o(1))\Phi(V)$ whilst the second is $o(\Phi(V))$. 
		
		The first term is 
		\[
		\frac{J_G(u)-J_G(u+w)}{w}=\frac{1}{w/\sigma}\int_0^{w/\sigma}\Phi(V+x)\dd x
		\]
		after a substitution. By the Gaussian bounds 
		\[
		\Phi(V)+x\Phi'(V)\leqs \Phi(V+x)\leqs \Phi(V)
		\]
		we see 
		\[
		\Phi(V)+\tfrac{w}{2\sigma}\Phi'(V)\leqs \frac{J_G(u)-J_G(u+w)}{w}\leqs \Phi(V)
		\]
		but the left hand side is 
		$
		\Phi(V)(1+O(\tfrac{w(1+V)}{2\sigma}))
		$
		since $-\Phi'(V)/\Phi(V)\asymp 1+V$. Thus, choosing 
		\begin{equation}\label{w 1}
			w=o(\sigma/(1+V))
		\end{equation}
		we have the desired asymptotic for the first term. 
		
		The second term satisfies
		\[
		\varepsilon_T \frac{J_G(u)+J_G(u+w)}{w}
		\ll 
		\varepsilon_T \frac{J_G(u)}{w}
		\ll 
		\varepsilon_T \frac{\sigma e^{-V^2/2}}{w(1+V)^2}
		\ll
		\varepsilon_T \frac{\sigma \Phi(V)}{w(1+V)}
		\]
		by the usual Gaussian tail estimates. Thus, choosing 
		\[
		w=\frac{\sigma}{1+V}\sqrt{\varepsilon_T}
		\]
		makes this $o(\Phi(V))$ whilst also satisfying \eqref{w 1}. 
	\end{proof}
	
	As in the upper bound, we shall work with the parameter
	\[
	u=V\sigma_T
	\]
	throughout. Specifying to zeta and letting 
	$\mc{X}(t)=\log|\zeta(\tfrac12+it)|$,
	 it suffices for us to establish the asymptotic 
	\[
	J_\mc{X}(u)=(1+o(1))J_G(u).
	\]
	Our upper bound for the measure can be readily adapted to prove the following upper bound. 
	
	\begin{prop}\label{J upper prop}
	For $V=o(\sqrt{\log\log T})$ we have 
	\[
	J_\mc{X}(V\sigma_T)\leqs (1+o(1))J_{G,\sigma_T}(V\sigma_T).
	\]
	\end{prop}
	
	This is fairly straightforward, so we defer the proof of this to our final subsection \ref{upper J sec}. For now we concentrate on proving the lower bound. For this, we shift away from the critical line so that we can mollify effectively. This is afforded by subharmonicity; the following allows us to deduce lower bounds on the critical line by those to the right (and for this particular lemma, $u$ can be taken more generally).  
	
	\begin{lem}\label{sub h lem}
		Let 
		\[
		\mc{X}_a(t)=\log|\zeta(\tfrac12+a+it)|.
		\]
		Then uniformly for $0<a\leqs 1$ and $u\geqs 0$ we have 
		\[
		J_{\mc{X}_a}(u)\leqs J_\mc{X}(u)+O(T^{-1}\log^2 T).
		\]
	\end{lem}
	\begin{proof}
		We first displace the pole of zeta and consider instead $F(s)=(s-1)\zeta(s)/s$. This is holomorphic in $\Re(s)>0$ and $|F(1/2+it)|=|\zeta(1/2+it)|$. We also have the bound $\log|F(s)|\leqs C\log(2+|s|)$ in the region 
		$\Re(s)\geqs 1/2$. Hence, the function
		\[
		f_u(s)=(\log|F(s)|-u)_+
		\]
		is continuous, non-negative, satisfies $f_u(s)\ll \log(2+|s|)$, and is subharmonic since $\log|F(s)|$ is subharmonic. 
		
		We claim that 
		\begin{equation}\label{f ineq}
			f_u(\tfrac12+a+it)\leqs \frac{a}{\pi}\int_\mb{R}\frac{(\mc{X}(v)-u)_+}{a^2+(t-v)^2} \dd v.
		\end{equation}
		Indeed, this follows by transforming subharmonicity inequalities on the disk to the half plane as we now show. For a subharmonic function $g$ on the unit disk we have 
		\[
		g(0)\leqs \frac{1}{2\pi}\int_{0}^{2\pi}g(re^{i\theta})\dd\theta 
		\]
		for any $0<r<1$. Map the unit disk to the right half-plane via 
		\[
		\psi(z)=\frac{1}{2}+it+a\frac{1+z}{1-z}.
		\]
		Then $\psi(0)=1/2+a+it$ and $f_u\circ\psi$ is subharmonic so that the above inequality gives
		\[
		f_u(\tfrac12+a+it)\leqs \frac{1}{2\pi}\int_{0}^{2\pi}f_u(\psi(re^{i\theta}))\dd\theta.
		\]
		We now take $r\to 1$: for $r\geqs 1/2$ we have $f_u(\psi(re^{i\theta}))\ll 1+|\log|\sin\theta/2||$ which is integrable, hence by dominated convergence we may take the limit inside the integral. Then since, 
		\[
		\psi(e^{i\theta})=\frac12+i\Big(t+a\cot(\theta/2)\Big),
		\]
		we have 
		\[
		f_u(\tfrac12+a+it)\leqs \frac{1}{2\pi}\int_{0}^{2\pi}(\mc{X}(t+a\cot(\theta/2))-u)_+\dd\theta
		\]
		since $|F(1/2+it)|=|\zeta(1/2+it)|$. Then, after substituting 
		\[
		v=t+a\cot(\theta/2),\qquad\qquad \frac{\dd\theta}{2\pi}=\frac{a\dd v}{\pi(a^2+(t-v)^2)},
		\]
		the inequality \eqref{f ineq} follows. 
		
		Integrating \eqref{f ineq} between $t\in[T,2T]$ gives
		\begin{multline*}
			\int_T^{2T}(\log|F(\tfrac12+a+it)|-u)_+ \dt
			\leqs 
			\int_T^{2T} (\mc{X}(v)-u)_+ \dd v 
			\\
			+\int_{\mb{R}\backslash[T,2T]}\int_T^{2T}\frac{a(\mc{X}(v)-u)_+}{\pi(a^2+(t-v)^2)} \dt \dd v
		\end{multline*}
		since $(a/\pi)\int_T^{2T} \dt/(a^2+(t-v)^2)\leqs 1$. Dividing through by $T$, the first term on the right is $J_\mc{X}(u)$. To estimate the second term, let $d$ denote the distance between $v$ and $[T,2T]$ and note that the inner integral satisfies 
		\[
		\int_T^{2T}\frac{a}{\pi(a^2+(t-v)^2)} \dt
		\ll
		\begin{cases}
			\min(1,d^{-1}),&\,\,\,\, 0<d\leqs T
			\\
			Td^{-2},&\,\,\,\, d>T.
		\end{cases}
		\]
		Applying this along with the bound $(\mc{X}(v)-u)_+\ll \log(2+|v|)$ gives that the second term is $\ll T^{-1}\log^2 T$. 
		
		It only remains to replace $F$ by $\zeta$ on the left hand side. This follows easily since 
		\[
		\log|F(\tfrac12+a+it)|-\log|\zeta(\tfrac12+a+it)|=O(T^{-2})
		\] 
		for $t\in [T,2T]$. This completes the proof.
	\end{proof}
	
	We are now required to show that for some shift $a$,  
	\begin{equation}\label{J shift lower}
		J_{\mc{X}_a}(V\sigma_T)\geqs (1+o(1))J_G(V\sigma_T)
	\end{equation}
	 since the error term $O(T^{-1}\log T)$ of Lemma \ref{sub h lem} is $o(J_G(V\sigma_T)$ by basic Gaussian bounds (e.g. see \eqref{J bound} below). We proceed to this in the following subsection.
	
	\subsection{Lower bounds for the distribution off the critical line and proof of the Theorem \ref{mainTheorem} lower bound}
	
	Since we are now working off the critical line, the job of $J_\mc{X}$ is done and we can return to working with the measure directly. The appropriate Gaussian bounds on the measure will then swiftly imply \eqref{J shift lower}. To deduce the Gaussian bounds, we follow the strategy of Radziwi\l\l--Soundararajan \cite{RS CLT}.  
	
	We first require some notation. Denote a set of mollifiers by 
	\[
	M_j(s)=
	\sum_{\substack{p\mid n\Rightarrow p\in (T_{j-1},T_j]\\
			\Omega(n)\leqs D_j}}
	\frac{\mu(n)}{n^s}
	\]
	 where $D_j=\lceil C_1B_j\rceil$ with $C_1$ sufficiently large. Let 
	\[
	M(s)=\prod_{j=0}^J M_j(s)
	=
	\sum_{n}
	\frac{b(n)}{n^s},
	\]
	so that 
	\[
	b(n)=\mathds{1}_{\substack{p|n\implies p\leqs T^\beta\\\Omega(n_j)\leqs D_j\forall j}}\,\,\mu(n),
	\]
	and note that this is a Dirichlet polynomial of length at most 
	$T^{\sum_{j=0}^J D_j\beta_j} \ll T^{\beta^{1/4}}=T^{o(1)}$.

	Also, let 
	\[
	\mc{V}_a(t)=\sum_{p\leqs T^\beta}\frac{1}{p^{2(1/2+a+it)}}
	\]
	As mentioned previously, our shift off the critical line is chosen to be 
	\[
	a=\frac{1}{\beta^2\log T}.
	\]
	
	Roughly speaking, the proof splits into two parts. First, the event where $\mc{V}_a$ is large can be shown to be rare. This is proved in the standard way with Chebyshev's inequality and the following second moment bound.

	\begin{prop}\label{V prop}
		We have 
		\[
		\frac{1}{T}\int_{t\in\mathscr{G}: \mathcal{P}_a(t)>V\sigma_T}|\mc{V}_a(t)|^2 \dt\ll \Phi(V).
		\]
	\end{prop}
	
	In the remaining case, on the set $\{\mc{X}_a\leqs u, \mc{P}_a>u\}$ -- recall the inclusion \eqref{lower} -- the contrary inequalities here mean that the approximation $\mc{X}_a\approx \mc{P}_a+\mc{V}_a$ must fail. Upon exponentiating, the approximation $\zeta^{-1}\approx M$ then also fails. But this is in contradiction with the following mollification bound, and hence the joint occurrence of these events must be rare. 
	
	\begin{prop}\label{mollifier prop}
		We have
		\[
		\frac{1}{T}\int_{t\in\mathscr{G}: \mathcal{P}_a(t)>V\sigma_T}|\zeta 
		M(\tfrac12+a+it)-1|^2 \dt=o(\Phi(V)).
		\]
	\end{prop}

	\begin{proof}[Proof of the lower bound in Theorem \ref{mainTheorem}]
		For simplicity, let $\mu$ denote the normalised Lebesgue 
		measure on the interval $[T,2T]$ and let $\mc{P}_a=\mc{P}_{J,a}$. Let $H>0$. Since
		\[
		\mathscr{G}\cap\{\mc{P}_{a}>u+H\}\subseteq \{\mc{X}_a>u\}\cup (\mathscr{G}\cap\{\mc{X}_a\leqs u,\mc{P}_{a}>u+H\})\]
		 we have 
		\[
		\mu\{\mc{X}_a>u\}\geqs \mu(\mathscr{G}\cap\{\mc{P}_{a}
		>u+H\})
		-
		\mu(\mathscr{G}\cap\{\mc{X}_a\leqs u,\mc{P}_{a}>u+H\}).
		\]
		The purpose of the shift $H$ is to exaggerate the difference between $\mc{X}_a$ and $\mc{P}
		_a$ in the rightmost set, which can then be leveraged.
		
		By Proposition \ref{lem:upper-prime},
		\begin{equation}\label{P meas}
		\mu(\mathscr{G}\cap\{\mc{P}_{a}>u+H\})\sim \Phi(V+
		\varepsilon_T V+H/
		\sigma_{a,T})
		\end{equation}
		where $\varepsilon_T=(\sigma_T/\sigma_{a,T})-1$.
		By a short Gaussian calculation this is then $\sim \Phi(V)$ provided $\varepsilon_TV=o(V^{-1})$ and $H=o(\sigma_{a,T}/V)$. Since, by \eqref{sigma_a}, we have 
		\[
		\varepsilon_T=(\tfrac12+o(1))\frac{\log (1/\beta)}{\log\log T}
		\]
		we have the first of these conditions on choosing $\beta\to0$ arbitrarily slowly since $V=o(\sqrt{\log\log T})$. The second condition; $H=o(\sigma_{a,T}/V)$, we can henceforth assume. 
		
		For the remaining set we decompose according to whether $|
		\mc{V}_a(t)|>H/4$ or $|\mc{V}_a(t)|\leqs H/4$. 
		In the former case, we have by Chebyshev and Proposition 
		\ref{V prop},
		\begin{equation}\label{large V meas}
			\mu(\mathscr{G}\cap\{\mc{X}_a\leqs u,\mc{P}_a>u+H, |
			\mc{V}_a(t)|>H/4\})
			<
			\frac{16}{H^2T}\int_{t\in \mathscr{G}:\mc{P}_a>u}|\mc{V}
			_a(t)|^2 \dt
			\ll 
			H^{-2}\Phi(V).
		\end{equation}
		
		Now consider the case $|\mc{V}_a(t)|\leqs H/4$. We first claim that for $t\in\mathscr{G}$, 
		\begin{equation}\label{M asymp}
			M(\tfrac12+a+it)\sim \prod_{p\leqs T^\beta}(1-p^{-1/2-a-it}).
		\end{equation}
		Indeed, each $M_j$ is essentially a truncated exponential Taylor expansion and undoing this process gives the claim, as follows. Let $I_j=(T_{j-1},T_j]$. Since 
		\[
		\sum_{p|n\implies p\in I_j}\frac{\mu(n)}{n^s}
		=
		\prod_{p\in I_j}(1-p^{-s})=\exp\Big(-\sum_{k\geqs 
		1}\frac{S_k(s)}{k}\Big)
		\] 
		with $S_k(s)=\sum_{p\in I_j}p^{-ks}$, we see
		\[
		M_j(s)
		=
		\sum_{\substack{p|n\implies p\in I_j\\\Omega(n)\leqs D_j}}\frac{\mu(n)}{n^s}
		=
		\sum_{\substack{m_1,m_2,\ldots \geqs 0\\m_1+2m_2+3m_3+
		\cdots\leqs D_j}}\prod_{k\geqs 1}\frac{(-S_k(s)/k)^{m_k}}{m_k!}.
		\]
		Therefore, by Rankin's trick, for any $1<r<\sqrt{2}$
		\begin{align*}
			\Big|\prod_{p\in I_j}(1-p^{-s})-M_j(s)\Big|
			\leqs & 
			r^{-D_j}\sum_{m_1,m_2,\ldots\geqs 0}
			\prod_{k\geqs 1}\frac{(r^k|S_k(s)|/k)^{m_k}}{m_k!}
			\\ = &
			r^{-D_j}\exp\bigg(r|S_1(s)|+\sum_{k\geqs 2}\frac{r^k|
			S_k(s)|}{k}\bigg)
			\\
			\leqs &  r^{-D_j}\exp\bigg(r|S_1(s)|+c_r\sum_{p\in I_j}
			p^{-2\sigma}\bigg)
		\end{align*}
		after trivially bounding $|S_k(s)|\ll \sum_{p\in I_j}p^{-2\sigma}$ for the $k\geqs 2$ terms. 
		Dividing through by $\prod_{p\in I_j}(1-p^{-s})$, we see
		\begin{align*}
			\Big|\frac{M_j(s)}{\prod_{p\in I_j}(1-p^{-s})}-1\Big|
			\leqs & 
			\exp\bigg(-D_j\log r+(r+1)|S_1(s)|+c'_r\sum_{p\in I_j}
			p^{-2\sigma}\bigg).
		\end{align*}	
		Now, on $\mathscr{G}$ we have $|S_1(s)|\leqs B_j$, whilst $\sum_{p\in I_j}p^{-2\sigma}\ll B_j$ always, so that on recalling $D_j=\lceil C_1B_j\rceil$ and taking $C_1$ large enough, the right hand side is $\leqs e^{-cB_j}$ for some $c>0$. On taking the product, we get the claim since $\prod_{j=0}^J(1+e^{-cB_j})\sim 1$. 
		
		From \eqref{M asymp}, after exponentiating the Euler product we see that for $t\in\mathscr{G}$
		\[
		|M(\tfrac12+a+it)|\leqs C\exp\Big(-\mathcal{P}_a(t)-\frac12\Re \mc{V}_a(t)\Big)
		\] 
		since prime cubes or higher contribute $\ll 1$ for $\sigma\geqs 1/2$. Thus, on the set $\mathscr{G}$ with $\mc{X}_a\leqs u$, $\mc{P}_a>u+H$ and $|\mc{V}_a|\leqs H/4$ we have 
		\[
		|\zeta M(\tfrac12+a+it)|\ll \exp(-7H/8)
		\]
		so that 
		\[
		|\zeta M(\tfrac12+a+it)-1|\geqs 1/2,
		\]
		say, on taking $H$ sufficiently large. Then, 
		\[
		\mu(\mathscr{G}\cap\{\mc{X}_a\leqs u,\mc{P}_a>u+H,|\mc{V}_a(t)|
		\leqs H/4\})\ll 
		\frac{1}{T}\int_{t\in\mathscr{G}: \mc{P}_a(t)>u}|\zeta
		M(\tfrac12+a+it)-1|^2 \dt
		=
		o(\Phi(V))
		\]
		by Proposition \ref{mollifier prop}. Combining this with \eqref{large V meas}, the union bound, and then 
		\eqref{P meas} gives 
		\begin{equation}\label{meas lower bound}
		\mu\{\mc{X}_a>V\sigma_T\}\geqs (1-o(1))\Phi(V)
		\end{equation}
		provided that $\beta\to 0$ arbitrarily slowly, $H\to\infty$ and 
		$H=o(\sigma_{a,T}/V)$ which is indeed possible since 
		$V=o(\sigma_{a,T})$. 
		
		We have shown that this lower bound holds for any $1\leqs V\leqs v_T$ with $v_T=o(\sqrt{\log\log T})$. Let $w_T=\max(4v_T,\sqrt{\sigma_T})$. Since this is also $o(\sqrt{\log\log T})$, we may integrate \eqref{meas lower bound} between $v=V\sigma_T$ and $w_T\sigma_T$ to see that 
		\[
		J_{\mc{X}_a}(V\sigma_T)
		\geqs (1-o(1))\int_{V\sigma_T}^{w_T\sigma_T}\Phi(\tfrac{v}{\sigma_T}) \dd v
		=(1-o(1))J_G(V\sigma_T)
		\]
		since the tail is negligible after a short Gaussian calculation using 
		\begin{equation}\label{J bound}
		J_{G}(V\sigma_T)\asymp \frac{\sigma_Te^{-V^2/2}}{V^2}.
		\end{equation}
		 By Lemma \ref{sub h lem} we see 
		\[
		J_{\mc{X}}(V\sigma_T)
		\geqs 
		(1-o(1))J_G(V\sigma_T)
		\]
		and combining this with the upper bound in Proposition \ref{J upper 
		prop}, we find that $J_{\mc{X}}(V\sigma_T)
		=
		(1+o(1))J_G(V\sigma_T)$. 
		Finally, by Lemma \ref{J gauss lem}
		we thus obtain 
		\begin{equation}\label{lower meas bound}
		\mu\{\mc{X}>V\sigma_T\}\geqs (1-o(1))\Phi(V).
		\end{equation}
		
		It only remains to replace $\sigma_T$ by $\sqrt{(1/2)\log\log T}$. The desired measure is $
		\mu\{\mc{X}>V'\sigma_T\}$ where 
		\[
		V'
		=
		V\frac{\sqrt{(1/2)\log\log T}}{\sigma_T}
		=
		(1+\varepsilon_T)V
		\]
		with, again, $\varepsilon_T=(\tfrac12+o(1)) \log(1/\beta)/\log\log T$. Since $V'=o(\sqrt{\log\log T})
		$, applying \eqref{lower meas bound} our desired measure is $\geqs (1-o(1))\Phi(V')$ which, by the same Gaussian calculation 
		following \eqref{P meas}, is $\sim \Phi(V)$. This completes the proof of the lower bound in 
		Theorem \ref{mainTheorem}.
	\end{proof}
	
	It now remains to prove Propositions \ref{J upper prop}, \ref{V prop}, and \ref{mollifier prop}, which we complete in the following subsections. 
	
	\subsection{Proof of Proposition \ref{V prop}} 
	Since $\sigma_T\geqs \sigma_{a,T}$ we have 
	\[
	\frac{1}{T}\int_{t\in\mathscr{G}: \mc{P}_{a}(t)>V\sigma_{T}}|\mc{V}
	_a(t)|^2 \dt
	\leqs 
	\frac{1}{T}\int_{t\in\mathscr{G}: \mc{P}_{a}(t)>V\sigma_{a,T}}|\mc{V}
	_a(t)|
	^2 \dt.
	\]
	Throughout then we let $u'=V\sigma_{a,T}$ and consider the integral over the set with $\mc{P}_{a}(t)>u'$.

	Decomposing into local sets and applying Chernoff gives
	\begin{equation}\label{V int upper}
		\frac{1}{T}\int_{t\in\mathscr{G}: \mc{P}_{a}(t)>u'}|\mc{V}_a(t)|^2 \dt
		\leqs 
		e^{-hu'}\sum_{n\geqs 0}e^{-hn}
		\frac{1}{T}\int_{t\in\mathscr{G}: w<\mc{P}_a(t)\leqs w+1}e^{h\mc{P}_a(t)}|\mc{V}_a(t)|^2 \dt
	\end{equation}
	with $h>0$ and $w=u'+n$. Then by Lemma \ref{DP approx lem}, the above integral is
	\[
	\leqs 
	\frac{4}{T}\int_{T}^{2T}|\mc{V}_a(t)|^2|A_{h,w}(t)|^2 \dt.
	\]
	Expanding $|A|^2$  this is 
	\[
	\frac{4}{(2\pi)^2}\int_{\mb{R}^2}
	\widehat{G}(\tau_1)\ol{\widehat{G}(\tau_2)}e^{-i w(\tau_1-\tau_2)}
	\frac{1}{T}\int_T^{2T}|\mc{V}_a(t)|^2D_{\tau_1,\tau_2,h}
	(t)\dt \dd \tau_1 \dd\tau_2
	\]
	in the notation of Section \ref{Localise sec}. Expanding $|\mc{V}|^2$ and applying \eqref{D form} the inner integral is 
	\[
	\sum_{p_1,p_2\leqs x}\sum_{m,n}
	\frac{a_{\tau_1,\tau_2,h}(m,n)}{(p_1^2p_2^2mn)^{1/2+a}}
	\frac{1}{T}\int_T^{2T}(p_1^2m/np_2^2)^{-it} \dt
	=
	\sum_{\substack{p_1,p_2\leqs x, m,n\\p_1^2m=p_2^2n}}
	\frac{a_{\tau_1,\tau_2,h}(m,n)}{(p_1^2p_2^2mn)^{1/2+a}}+O(T^{-1+\varepsilon})
	\]
	by orthogonality since $m,n\leqs T^{o(1)}$ and $a(m,n)$ satisfies the divisor bound. The error term here contributes $O(T^{-1+\varepsilon}/h)$ to \eqref{V int upper} which is negligible. 
	
	For the main term we distinguish between the cases $p_1=p_2$ and $p_1\neq p_2$, with the former case leading to a new main term.  When $p_1\neq p_2$ we must have $m=p_2^2\ell$ and $n=p_1^2\ell$, $\ell\geqs 1$, and so the above sum is  
	\begin{equation}\label{sum decomp}
		\bigg(\sum_{p\leqs x}\frac{1}{p^{2+4a}}\bigg)\sum_n
		\frac{a_{\tau_1,\tau_2,h}(n,n)}{n^{1+2a}}
		+
		\sum_{\substack{p_1,p_2\leqs x\\p_1\neq p_2}}\frac{1}{(pq)^{2+4a}}
		\sum_{\substack{n\geqs 1}}
		\frac{a_{\tau_1,\tau_2,h}(p_2^2n,p_1^2n)}{n^{1+2a}}.
	\end{equation}
	Integrating the first term against $|\widehat{G}(\tau_j)|$ and applying 
	\eqref{diag a sum} gives  
	\begin{equation}\label{main cont}
		\ll 
		\int_{\mb{R}^2}|\widehat{G}(\tau_1)\widehat{G}(\tau_2)|
		\bigg(\sum_{p\leqs x}\frac{1}{p^{2+4a}}\bigg)\sum_n
		\frac{a_{\tau_1,\tau_2,h}(n,n)}{n^{1+2a}}\dd \tau_1 \dd \tau_2
		\ll 
		\frac{e^{h^2\sigma_{a,T}^2/2}}{\sigma_{a,T}}.
	\end{equation}
	Applying this in \eqref{V int upper} gives a main term of size 
	\[
	\ll e^{-hu'}\frac{e^{h^2\sigma_{a,T}^2/2}}{h\sigma_{a,T}}\ll \frac{e^{-V^2/2}}{V}\ll \Phi(V)
	\]
	on choosing $h=V/\sigma_{a,T}$ and recalling $u'=V\sigma_{a,T}$. 
	
	It remains to bound the contribution from the second sum of \eqref{sum decomp}, as given by 	
	\[
	\sum_{\substack{p_1,p_2\leqs x\\p_1\neq p_2}}\frac{1}{(p_1p_2)^{2+4a}}
	\sum_{\substack{\ell\geqs 1}}
	\frac{a_{\tau_1,\tau_2,h}(p_2^2\ell,p_1^2\ell)}{\ell^{1+2a}}.
	\]
	As before, the outer sum over $p_1,p_2$ is bounded so we can essentially ignore this and concentrate on the inner sum. If we remove the restriction on the prime factors for now, then for any given $p_1,p_2$ the inner sum is given by  
	\[
	\bigg(\prod_{\substack{p\leqs T^\beta\\p\neq p_1,p_2}}
	\sum_{m\geqs 0}\frac{(h+i\tau)^{2m}}{2^{2m}m!^2p^{m(1+2a)}}
	\bigg)
	\cdot 
	\prod_{j=1}^2\sum_{m\geqs 0}\frac{(h+i\tau)^{2m+2}}{2^{2m+2}m!(m+2)!p_j^{m(1+2a)}}
	\]
	where $\tau=\tau_1-\tau_2$.
	
	Completing the first factor to all primes $p\leqs T^\beta$, it is given by 
	\[
	\prod_{p\leqs T^\beta}I_0\bigg(\frac{h+i\tau}{p^{1/2+a}}\bigg)
	\ll
	e^{{h^2\sigma_{a,T}^2}/2} \cdot e^{-\tau^2\sigma_{a,T}^2/2}, 
	\]
	as before. The local factors at $p_1,p_2$ are then given by
	\[
	\prod_{j=1}^2\frac{\sum_{m\geqs 0}{(h+i\tau)^{2m+2}}/{(2^{2m+2}(m+2)!m! p_j^{m(1+2a)}})}
	{\sum_{m\geqs 0}{(h+i\tau)^{2m}}/{(2^{2m}m!^2 p_j^{m(1+2a)}})},
	\]
	by \eqref{a on pp}, and after pulling out a factor of $|h+i\tau|^4$ this is in turn
	\[
	\ll (h^2+\tau^2)^2
	\]
	since $\tau_j$ are bounded. 
	When removing the prime factor restrictions, the error for each local factor not containing $p_1$ or $p_2$ is $\ll e^{-K_i/2}$ as before. For the local factors at $p_1,p_2$ the errors are at worst 
	\[
	e^{-K_i/2}\frac{(h+|\tau_1|+|\tau_2|)^4}{|h+i(\tau_1-\tau_2)|^4}\ll |h+i\tau|^{-4}e^{-K_i/2}.
	\]
	
	Combining these estimates, we have 
	\begin{multline*}
		\int_{\mb{R}^2}|\widehat{G}(\tau_1)\widehat{G}(\tau_2)|
		\sum_{\substack{p_1,p_2\leqs y\\p_1\neq p_2}}\frac{1}{(pq)^{2+4a}}
		\sum_{\substack{\ell\geqs 1}}
		\frac{a_{\tau_1,\tau_2,h}(p_2^2\ell,p_1^2\ell)}{\ell^{1+2a}}
		\dd \tau_1 \dd \tau_2
		\\
		\ll 
		e^{{h^2\sigma_{a,T}^2}/2} \int_{\mb{R}^2}|\widehat{G}(\tau_1)\widehat{G}(\tau_2)| |h+i\tau|^4 e^{-\tau^2\sigma_{a,T}^2/2}(1+o(|h+i\tau|^{-4})) \dd \tau_1 \dd \tau_2
	\end{multline*}
	which is $\ll \sigma_{a,T}^{-1}e^{{h^2\sigma_{a,T}^2}/2}$, as before. Thus, applying this in \eqref{V int upper} gives $\ll \Phi(V)$ also. This completes the proof of Proposition \ref{V prop}.

	\subsection{Proof of Proposition \ref{mollifier prop}} Again, since we are seeking an upper bound, we may consider the integral over the set with $\mc{P}_a>u'=V\sigma_{a,T}$. As usual, we begin by decomposing to local sets and applying Lemma \ref{DP approx lem}:
	\begin{multline}\label{molly decomp}
	\frac{1}{T}\int_{t\in\mathscr{G}: \mc{P}_a(t)>u'}|\zeta M(\tfrac12+a+it)-1|
	^2 \dt
	\\
	\leqs 
	4e^{-hu'}\sum_{n\geqs 0}e^{-hn}\cdot\frac{1}{T}\int_{T}^{2T}|A_{h,w}
	(t)|^2|\zeta M(\tfrac12+a+it)-1|^2 \dt
	\end{multline}
	where $w=u'+n$ and $h>0$.  
	
	We proceed by expanding the square of $|A|^2$ and computing the  twisted mean square of $\zeta M-1$. Our main input here is the following.  
	
	\begin{lem}\label{twisted mollify mean lem}
	Let $m,n\ll T^\varepsilon$ be $T^{\beta}$-smooth and suppose $\Omega(m_j)+\Omega(n_j)
	\leqs D_j$ for all $j\leqs J$. Then 
	\begin{multline*}
	\frac{1}{T}\int_T^{2T}|\zeta M(\tfrac12+a+it)-1|^2\bigg(\frac{m}{n}
	\bigg)^{-it} \dt
	\\=
	\zeta(1+2a)W_{a}(m,n)-\mathds{1}_{m=n}+\zeta(1-2a)C_{a,T}W_{-a}(m,n) +O(T^{-1/2+\epsilon})
	\end{multline*}
	where 
	\[
	W_\lambda(m,n)
	=
	\frac{1}{(mn)^{1/2+\lambda}}\sum_{d_1,d_2}
	\frac{b(d_1)b(d_2)}{(d_1d_2)^{1+a+\lambda}}(md_1,nd_2)^{1+2\lambda}
	\]
	with $b(n)$ the coefficients of $M(s)$, and $C_{a,T}=\frac{1}{T}\int_T^{2T}(t/2\pi)^{-2a} \dt$. 
	\end{lem}

	\begin{proof}
	Expanding $|\zeta M-1|^2=|\zeta M|^2-2\Re \zeta{M}+1$ gives three integrals. The first of these is
	\[
	\frac{1}{T}\int_T^{2T}|\zeta M(\tfrac12+a+it)|^2\bigg(\frac{m}{n}
	\bigg)^{-it} \dt
	=
	\sum_{d_1,d_2}\frac{b(d_1)b(d_2)}{(d_1d_2)^{1/2+a}}
	\frac{1}{T}\int_T^{2T}|\zeta(\tfrac12+a+it)|^2\bigg(\frac{d_1m}{d_2n}
	\bigg)^{-it} \dt
	\]
	after expanding the square of $M$. Reducing the fraction in the integrand to lowest terms and applying Lemma 4 of \cite{RS CLT}, this becomes
	\[
	\sum_{d_1,d_2}\frac{b(d_1)b(d_2)}{(d_1d_2)^{1/2+a}}
	\bigg[\zeta(1+2a)\frac{(d_1m,d_2n)^{1+2a}}{(d_1d_2mn)^{1/2+a}}
	+
	\zeta(1-2a)C_{a,T}\frac{(d_1m,d_2n)^{1-2a}}{(d_1d_2mn)^{1/2-a}}
	+
	O(T^{-1/2}\min(d_1m,d_2n)\bigg].
	\]
	Summing the error and using $m,n,d_j\ll T^\epsilon$ gives an error $O(T^{-1/2+\varepsilon})$ whilst the main term is $\zeta(1+2a)W_{a}(m,n)+\zeta(1-2a)C_{a,T}W_{-a}(m,n)$. 
	
	The second integral is 
	\[
	\frac{1}{T}\int_T^{2T}2\Re (\zeta {M}(1/2+a+it))\bigg(\frac{m}{n}
	\bigg)^{-it} \dt
	=
	\sum_{d_1\leqs T, d_2}\frac{b(d_2)}{(d_1d_2)^{1/2+a}}(\mathds{1}_{d_1d_2m=n}+\mathds{1}_{d_1d_2n=m})+O(T^{-1/2+\epsilon})
	\]
	which follows easily on applying the approximation $\zeta(s)=\sum_{n\leqs cT}n^{-s}+O(T^{\sigma-1})$, and estimating off diagonals trivially. Since $m,n\ll T^{\epsilon}$ we may remove the restriction $d_1\leqs T$. Then forming the convolution, the first main term is 
	\[
	\mathds{1}_{m|n}\bigg(\frac{m}{n}\bigg)^{1/2+a}\sum_{d|n/m}b(d)
	\]
	but since $\Omega(d_j)\leqs \Omega(n_j)\leqs D_j$, we have $b(d)=\mu(d)$ so that the above is simply $\mathds{1}_{m=n}$. The same holds for the second main term here, of course. 
	
	Finally, the third integral is simply
	\[
	\frac{1}{T}\int_T^{2T}\bigg(\frac{m}{n}
	\bigg)^{-it} \dt
	=
	\mathds{1}_{m=n}+O(T^{-1+\varepsilon})
	\]
	and putting all three together gives the result.
	\end{proof}
	
	As usual, since the integrals over $\tau_1,\tau_2$ are finite and $
	\widehat{G}$ is bounded, the contribution from the error term in 
	Lemma \ref{twisted mollify mean lem} is $O(T^{-1/2+\varepsilon})$. 
	We can also show that the contribution from the term $
	\zeta(1-2a)W_{-a}(m,n)$ is negative in total. Indeed, $\zeta(1-2a)<0$ 
	whilst the remaining sum can be diagonalised using the 
	Poisson kernel, following Lemma 1 of \cite{ABS}. By orthogonality we 
	have for any $\sigma>0$, 
	\[
	\frac{(m,n)^{2\sigma}}{(mn)^\sigma}
	= \prod_p p^{-\sigma|m_p-n_p|}
	=
	\prod_p(1-p^{-2\sigma})\int_0^1 \frac{e((m_p-n_p)\theta_p)}{|1-e(\theta_p)p^{-\sigma}|^2}\dd\theta_p.
	\]
	Applying this in $W_{-a}(m,n)$ we see that, by separability, we may fold all sums and $\tau$ integrals back up to give a modulus square in the integrand, giving positivity. 
	
	Hence, so far we have 
	\begin{multline}\label{inner sum to compute}
	\frac{1}{T}\int_{T}^{2T}|A_{h,w}
	(t)|^2|\zeta M(\tfrac12+a+it)-1|^2 \dt
	\leqs 
	\frac{1}{(2\pi)^2}\int_{\mb{R}^2}\widehat{G}(\tau_1)\overline{\widehat{G}(\tau_2)}
	e^{-iw(\tau_1-\tau_2)}
	\\
	\times \sum_{m,n}
	\frac{a_{\tau_1,\tau_2,h}(m,n)}{(mn)^{1/2+a}}(\zeta(1+2a)W_{a}(m,n)-
	\mathds{1}_{m=n})
	\dd \tau_1 \dd \tau_2 +O(T^{-1/2+\varepsilon})
	\end{multline}
	and it remains to estimate the inner sum. 
	
	We first compute $\zeta(1+2a)W_{a}(m,n)$. Let  
	\[
	Z(s)=\prod_{p\leqs T^\beta}(1-p^{-s})^{-1}=\sum_n \frac{z(n)}{n^s},\qquad Z'(s)=\prod_{p> T^\beta}(1-p^{-s})^{-1}
	\]
	so that $\zeta(1+2a)=Z(1+2a)Z'(1+2a)$. Write 
	\[
	Z'(1+2a)=1+\varepsilon_T
	\]
	and note that  
	\begin{equation}\label{eps bound}
	\varepsilon_T
	\ll
	\sum_{p>T^\beta}\frac{1}{p^{1+2a}}\ll \frac{T^{-2a\beta}}{a\beta\log T}
	=
	\beta e^{-2/\beta}.
	\end{equation}
	Then 
	\begin{align*}
	\zeta(1+2a)W_{a}(m,n)
	= &
	(1+\varepsilon_T)Z(1+2a)\sum_{d_1,d_2}\frac{b(d_1)b(d_2)}{(mn)^{1/2+a}(d_1d_2)^{1+2a}}(md_1,nd_2)^{1+2a}
	\\
	= &
	(1+\varepsilon_T)
	\sum_{mc_1d_1=nc_2d_2}\frac{z(c_1)z(c_2)b(d_1)b(d_2)}{(c_1c_2d_1d_2)^{1/2+a}}.
	\end{align*}
	
	Let $Z_j(s)=\prod_{T_{j-1}<p\leqs T_j}(1-p^{-s})^{-1}$ and write
	\[
	Z_j(s)M_j(s)=1+E_j(s)
	\]
	with $E_j(s)=\sum_{n}e_j(n)n^{-s}$ so that 
	\[
	e_j(n)=-\mathds{1}_{p|n\implies T_{j-1}<p\leqs T_j}\sum_{\substack{d|n\\\Omega(d)>D_j}}\mu(d).
	\]
	In particular, note that $e_j(n)=0$ if $\Omega(n_j)\leqs D_j$. Then, factorising over the $j$ and forming the convolution $z*b$ we arrive at 
	\[
	\zeta(1+2a)W_{a}(m,n)
	=
	(1+\varepsilon_T)\prod_{j=0}^J \big(\mathds{1}_{m_j=n_j}+\mc{E}_j(m_j,n_j)
	\big)
	\]
	where
	\[
	\mc{E}_j(m,n)=\frac{(m,n)^{1+2a}}{(mn)^{1/2+a}}\sum_{\ell}\frac{e_j(\ell m/(m,n))e_j(\ell n/(m,n))}{\ell^{1+2a}}.
	\]
	
	Let us now apply this formula in \eqref{inner sum to compute}. Factorising the $m,n$ sum over $j$ we have 
	\[
	\sum_{m,n}
	\frac{a_{\tau_1,\tau_2,h}(m,n)}{(mn)^{1/2+a}}(\zeta(1+2a)W_{a}(m,n)-
	\mathds{1}_{m=n})
	=
	(1+\varepsilon_T)\prod_{j=0}^J(\mc{M}_j+\mc{R}_j)-\prod_{j=0}^J 
	\mc{M}_j
	\]
	where 
	\[
	\mc{M}_j=\sum_{n_j}\frac{a_{\tau_1,\tau_2,h}(n_j,n_j)}{n_j^{1+2a}}
	\]
	and 
	\[
	\mc{R}_j=\sum_{m_j,n_j}\frac{a_{\tau_1,\tau_2,h}(m_j,n_j)}{(m_jn_j)^{1/2+a}}\mc{E}_j(m_j,n_j).
	\]
	
	Our aim now is to show that 
	\begin{equation}\label{relative error}
	|\mc{R}_j|\leqs e^{-cD_j}|\mc{M}_j|.
	\end{equation}
	From this it follows that 
	\[
	(1+\varepsilon_T)\prod_{j=0}^J(\mc{M}_j+\mc{R}_j)-\prod_{j=0}^J 
	\mc{M}_j
	\ll
	(\varepsilon_T+\eta'_T)\prod_{j=0}^J |\mc{M}_j|
	\]
	where $\eta'_T\ll\sum_{j=0}^J e^{-cD_j}=o(1)$.
	The first factor is then $o(1)$ whilst, as usual, from \eqref{diag a sum}
	\[
	\prod_{j=0}^J |\mc{M}_j|\ll e^{{h^2\sigma_{a,T}^2}/2} \cdot e^{-(\tau_1-
	\tau_2)^2\sigma_{a,T}^2/2}.
	\]
	Applying this in \eqref{inner sum to compute} and then \eqref{molly 
	decomp} we see 
	\[
	\frac{1}{T}\int_{t\in\mathscr{G}: \mc{P}_a(t)>u'}|\zeta M(\tfrac12+a+it)-1|
	^2 \dt
	\ll
	(\varepsilon_T+\eta'_T) \frac{e^{-hu'}e^{{h^2\sigma_{a,T}^2}/2}}
	{h\sigma_{a,T}}
	=
	o(\Phi(V)),
	\]
	as desired, on recalling $u'=V\sigma_{a,T}$ and choosing $h=V/
	\sigma_{a,T}$. 
	
	It remains to establish \eqref{relative error}. By the usual argument 
	giving \eqref{diag a sum} and a Taylor expansion we have 
	\begin{equation}\label{M bound}
	 |\mc{M}_j|
	=
	(1+o(1))\prod_{T_{j-1}<p\leqs T_j}\bigg|I_0\bigg(\frac{h+i(\tau_1-
	\tau_2)}
	{p^{1/2+a}}\bigg)\bigg|
	\geqs \tfrac12 e^{-cq_j}
	\end{equation}
	for some $c$ dependent on $\Omega$ where 
	\[
	q_j=\sum_{T_{j-1}<p\leqs T_j}\frac{1}{p^{1+2a}}.
	\]
	On the other hand, since 
	\[
	|e_j(n)|\leqs 2^{-D_j}\sum_{d|n}|\mu(d)|2^{\Omega(d)}=2^{-D_j}3^{\omega(n)}, 
	\]
	by the trivial bound for $|a_{\tau_1,\tau_2,h}(m,n)|$ given in \eqref{crude}, we see that 
	\begin{equation}\label{R bound}
	|\mc{R}_j|\leqs 4^{-D_j}\sideset{}{^{(j)}}\sum_{\ell, m,n}\frac{g(m)g(n)(3(|\alpha_1|+|\alpha_2|)/2)^{\Omega(m)+\Omega(n)}9^{\omega(\ell)}}{(\ell[m,n])^{1+2a}}
	\leqs 4^{-D_j}e^{Cq_j}
	\end{equation}
	for some $C$ after expressing each sum as an Euler product. On recalling that $D_j=\lceil C_1B_j\rceil$ with $B_0=C_0\log\log T$ and $B_j=\beta_j^{-3/4}$ for $j\geqs 1$, we see that $q_j\leqs  \varepsilon D_j$ for all $j\geqs 0$ on taking $C_1$ sufficiently large. Hence, on combining \eqref{R bound} and \eqref{M bound} we find that 
	\[
	|\mc{R}_j|/|\mc{M}_j|\leqs e^{-cD_j}
	\]
	for some $c>0$, as desired. This completes the proof of Proposition 
	\ref{mollifier prop}.

	\subsection{Proof of \Cref{J upper prop}}\label{upper J sec}
	
	We recall the bound in \eqref{J bound}:
	\begin{equation*}
	J_{G}(V\sigma_T)\asymp \frac{\sigma_Te^{-V^2/2}}{V^2}
	\end{equation*}
	to be used throughout. 
	Let 
	\[
	\mu(y)=\frac{1}{T}\textup{meas} \bigg \{t\in [T,2T] : \log|
	\zeta(\tfrac12+it)|
	 \geqs y \bigg\}
	\]
	and split the integral into three parts:
	\[
	J_{\mc{X}}(V\sigma_T)
	=
	\int_{V\sigma_T}^{V^{1/2}\sigma_T^{3/2}}\mu(y)\dd y
	+
	\int_{V^{1/2}\sigma_T^{3/2}}^{\log\log T}\mu(y)\dd y
	+
	\int_{\log\log T}^\infty\mu(y)\dd y=I_1+I_2+I_3,
	\]
	say.
	
	In $I_1$ we apply our upper bound for the measure which holds uniformly on the range of integration since $\sqrt{V\sigma_T}=o(\sqrt{\log\log T})$. This gives 
	\[
	I_1
	=
	\sigma_T \int_{V}^{(V\sigma_T)^{1/2}}\mu(\sigma_Ty) \dd y
	\leqs 
	(1+o(1)) \sigma_T\int_{V}^{(V\sigma_T)^{1/2}}\Phi(y) \dd y
	\leqs 
	(1+o(1))J_G(V\sigma_T)
	\]
	after extending to the full integral. 
	
	In $I_2$ we apply monotonicity of $\mu$, estimate the integral trivially, and apply our upper bound on the measure again to give
	\[
	I_2
	\leqs 
	(\log\log T) \mu(V^{1/2}\sigma_T^{3/2})
	\leqs 
	(1+o(1))(\log\log T)\Phi(\sqrt{V\sigma_T})
	\ll
	(\log\log T)\frac{e^{-V\sigma_T/2}}{\sqrt{V\sigma_T}}
	\]
	and this is $o(J_{G}(V\sigma_T))$ after a short calculation with \eqref{J bound}.
	
	Finally, in $I_3$ we use Chernoff's inequality to bound $\mu(y)$ in terms of the second moment:
	\[
	\mu(y)\leqs e^{-2y}\frac{1}{T}\int_T^{2T}|\zeta(\tfrac12+it)|^2 \dt \ll e^{-2y}\log T.
	\]
	This gives 
	\[
	I_3\ll \frac{1}{\log T}=o(J_{G}(V\sigma_T)),
	\]
	for $V=o(\sqrt{\log\log T})$, again by \eqref{J bound}. This completes the proof of Proposition \ref{J upper prop}.

\end{document}